\documentclass[11pt]{amsart}

\usepackage[T1]{fontenc}
\usepackage[utf8]{inputenc}

\usepackage{hyperref}

\allowdisplaybreaks[4]
\usepackage{algorithm}
\usepackage{algpseudocode}

\usepackage{amsmath,mathtools}
\usepackage{amssymb,bbm}
\usepackage{mathrsfs}
\usepackage{amsthm}
\usepackage{bm}
\usepackage{graphicx}
\usepackage{tikz}
\usepackage{epstopdf}
\usepackage{booktabs}
\usepackage{epsfig}

\usepackage[caption=false]{subfig}
\usepackage{caption}

\usepackage{float}

\newfloat{longfigure}{htbp}{lof}
\floatname{longfigure}{Figure}
\newsubfloat{longfigure}

\usepackage{geometry}
\usepackage{color}

\usepackage{color}
\theoremstyle{plain}
\newtheorem{lemma}{Lemma}[section]
\newtheorem{theorem}[lemma]{Theorem}

\newtheorem{remark}[lemma]{Remark}

 \makeatletter
\@namedef{subjclassname@2020}{%
  \textup{2020} Mathematics Subject Classification}
\makeatother
\numberwithin{equation}{section}

\begin{document}
\title[Error estimates of SACE with fractional noise]{Optimal order error estimates of a full discretization to stochastic Allen-Cahn equation driven by fractional noise}
\author{Minxing Zhang, Yongkui Zou, Shimin Chai}
\address{School of Mathematics, Jilin University, Changchun 130012, China}
\email{zhangminxingjlu@163.com, zouyk@jlu.edu.cn, chaism@jlu.edu.cn}

\author{Qingguang Guan}
\address{School of Mathematics and Natural Sciences, University of Southern Mississippi, Hattiesburg, USA}
\email{qingguang.guan@usm.edu}
\thanks{The work is supported by Jilin Provincial Department of Science and Technology (20240301017GX) and National Natural Science Foundation of China (12571428).}
\begin{abstract}
 	In this paper, we investigate numerical approximations of a stochastic Allen-Cahn equation driven by additive fractional Brownian motion using a spectral Galerkin method combined with a drift-implicit Euler scheme. The main analytical challenge stems from the fact that stochastic integrals with respect to fractional Brownian motion are not martingales, which results in a lack of standard tools for estimating their $p$-th moments. By exploiting the Kahane–Khintchine inequality together with the It\^o isometry for fractional Brownian motion, we establish sharp space–time regularity estimates for the associated stochastic convolution. Utilizing the Sobolev-Slobodeckij norm and the Gaussian structure of the stochastic convolution, we establish its boundedness in the uniform norm. Based on these results, we further derive sharp space–time regularity estimates for the exact mild solution and prove the optimal $L^p$-strong convergence order of the proposed full discretization. Finally, numerical experiments are presented to illustrate and validate the theoretical findings.
\end{abstract}

\maketitle

\section{Introduction}
\label{Sect10.1}
Fractional Brownian motion (fBm) has attracted considerable attention and is applied to many fields such as hydrology \cite{Mandelbrot1968}, finance \cite{Guasoni2006}, medicine \cite{ChangShyang2011} and so on \cite{HuYaozhong2008}. In certain situations, fBm provides a more accurate characterization of random disturbances than classical Brownian motion. For example, fBm is suitable for modeling the widths of consecutive annual tree rings and temperature variations at a specific location \cite{Shiryaev1999}, and it can also be applied to simulate turbulence in incompressible fluid flows and to model electricity prices in a liberalized electricity market \cite{Simonsen2003}.

Over the past decades, numerous works have emerged on the theoretical analysis of stochastic partial differential equations (SPDEs) driven by fBm \cite{Duncan2009,Grecksch1999,Maslowski2003}. Meanwhile, a few efforts have been devoted to numerical approximations to SPDEs driven by fBm. Cao et al.\ \cite{CaoYanzhao2017,CaoYanzhao2018} investigate optimal order strong error estimates for a spatial approximation to SPDEs with globally Lipschitz coefficients driven by fBm with Hurst parameter less than or equal to $\frac{1}{2}$. Wang et al.\ \cite{WangXiaojie2017} derive sharp mean-square regularity results and optimal strong convergence order for a spectral Galerkin and linear implicit Euler approximation to SPDEs driven by fBm with Hurst parameter larger than $\frac{1}{2}$. Cai et al.\ \cite{CaiMeng2024} study weak convergence order of a spectral Galerkin and exponential Euler approximation to SPDEs driven by fBm with Hurst parameter larger than $\frac{1}{2}$.

The stochastic Allen-Cahn equation models thermal perturbations and plays a key role in phase-field theory as well as in the simulation of rare events in infinite-dimensional stochastic systems \cite{Cerrai2003}. There have already been numerous works on strong convergence error estimates \cite{Brehier2019_2,Brehier2019,Larsson2015,Kovacs2018,QiRuisheng2019,WangXiaojie2020} and weak convergence error estimates \cite{CuiJianbo2019,CuiJianbo2021,WangXiaojie2021,ZhangZou2026JSC} for numerical approximations to stochastic Allen-Cahn equation driven by standard Brownian motion. However, to the best of our knowledge, no existing work focuses on sharp regularity estimates and numerical approximations to the stochastic Allen-Cahn equation driven by fractional noise.

The purpose of this paper is to investigate optimal $L^p$-strong convergence order of a spectral Galerkin and drift-implicit Euler approximation to stochastic Allen-Cahn equation driven by additive fractional noise. In stochastic analysis, the It\^o integral with respect to standard Brownian motion is a martingale, and hence the estimates of its $p$-th moments easily follow from the Burkholder-Davis-Gundy inequality \cite{DaPrato2014}. However, the stochastic integral with respect to fBm is no longer a martingale and the estimates of its $p$-th moments become challenging. The key technical contribution is to obtain $p$-th moments estimates for the stochastic convolution with respect to fBm by applying the Kahane-Khintchine inequality and It\^o isometry for fBm. Moreover, utilizing the Sobolev-Slobodeckij norm and the Gaussian structure of the stochastic convolution, we establish its boundedness in the uniform norm. Based upon these, we prove sharp spatial and temporal regularity estimates for the exact mild solution and derive error estimates. We show that the spatial and temporal convergence orders coincide with the spatial regularity order and the temporal H\"older regularity order of the exact mild solution, respectively, presenting the optimal order error estimates.

The rest of this paper is organized as follows. In Section \ref{Sect10.2}, we  introduce some properties of fBm. In Section \ref{Sect10.3} we describe a stochastic Allen-Cahn equation driven by additive fBm and derive sharp space–time regularity estimates of its exact mild solution. In Section  \ref{Sect10.4}, we construct a fully discrete scheme and establish a priori estimates. In Section \ref{Sect10.5}, we prove the optimal $L^p$-strong convergence order of the full discretization. Finally, in Section \ref{Sect10.6}, we present some numerical experiments to illustrate the theoretical results.

\section{Preliminaries}
\label{Sect10.2}

\subsection{Some working spaces and properties}
Let $(U,(\cdot, \cdot)_{U})$ and $(V,(\cdot, \cdot)_{V})$ be two real separable Hilbert spaces and $(\Omega,\mathcal{F},\mathbb{P})$ be a complete probability space. By $\mathcal{L}(U;V)$ we denote the Banach space of all bounded linear operators from $U$ to $V$ endowed with operator norm. For simplifying notations, we write $\mathcal{L}(U) = \mathcal{L}(U;U)$.

For any $T \in \mathcal{L}(U)$, let $\{\sigma_k\}_{k \in \mathbb{N}}$ be the eigenvalues of $(TT^*)^{\frac{1}{2}}$. For any $1\le p<\infty$, define the Banach space of linear operators $\displaystyle \mathcal{L}_p(U) = \big\{T\in\mathcal{L}(U):\ \|T\|_{\mathcal{L}_p(U)} = \big(\sum_{k=1}^{\infty}\sigma_k^p\big)^{\frac{1}{p}}<\infty\big\}$.
Let $\{e_k\}_{k=1}^{\infty}$ be an orthonormal basis of $U$ and define $\displaystyle\mathrm{Tr}(T) = \sum_{k=1}^{\infty}(Te_{k}, e_{k})_{U}$ if the summation is finite. Obviously, $T\in\mathcal{L}_1(U)$ is a trace class operator  satisfying $|\mathrm{Tr}(T)| \le \|T\|_{\mathcal{L}_1(U)}$. 
Furthermore, for any $S\in \mathcal{L}(U)$ and $T\in\mathcal{L}_1(U)$, we have \cite{DaPrato2014,Debussche2011}
\begin{equation}\label{eq3.2.0}
	\mathrm{Tr}(ST)=\mathrm{Tr}(TS),\ |\mathrm{Tr}(ST)|\le\|S\|_{\mathcal{L}(U)}|\mathrm{Tr}(T)|\le\|S\|_{\mathcal{L}(U)}\|T\|_{\mathcal{L}_1(U)}.
\end{equation}
$\mathcal{L}_2(U;V)$ is the space of Hilbert-Schmidt operators from $U$ to $V$, which is also a Hilbert space with inner product and norm
\begin{equation}\label{eq3.2.0.1}
	( S, T)_{\mathcal{L}_{2}(U;V)} =\sum_{k=1}^{\infty}( S e_{k}, T e_{k})_{V}=\mathrm{Tr}(T^{*} S),\quad 
	\|T\|^2_{\mathcal{L}_{2}(U;V)} = \mathrm{Tr}(TT^*).
\end{equation}
For simplicity of notation, we denote by $\mathcal{L}_2(U) = \mathcal{L}_2(U;U)$. Then,  for any $S\in \mathcal{L}(U;V)$, $T_1,T_2 \in \mathcal{L}_2(U)$, we have \cite{DaPrato2014,Kruse2014}
\begin{equation}\label{eq7.2.3}
	\begin{aligned}
		&\|ST_1\|_{\mathcal{L}(U;V)}\le\|ST_1\|_{\mathcal{L}_2(U;V)}\le\|S\|_{\mathcal{L}(U;V)}\|T_1\|_{\mathcal{L}_2(U)},\\ &\|T_1T_2\|_{\mathcal{L}_2(U)}\le\|T_1T_2\|_{\mathcal{L}_1(U)}\le\|T_1\|_{\mathcal{L}_2(U)}\|T_2\|_{\mathcal{L}_2(U)}.
	\end{aligned}
\end{equation}

For any integer $m\ge 1$, by $\mathcal{C}_b^m(U)$ we denote the space of not necessarily bounded functions $\phi: U \rightarrow \mathbb{R}$ having continuous and bounded Fréchet derivatives up to order $m$. We endow it with a seminorm $|\cdot|_{\mathcal{C}_b^m(U)}$ defined as the smallest constant $C \ge 0$ satisfying
\begin{equation*}
	\sup _{u \in U}|D^{m} \phi(u)(h_{1}, \cdots, h_{m})| \le C\|h_{1}\|_{U} \cdots\|h_{m}\|_{U}, \quad \forall h_{1}, \cdots, h_{m} \in U,
\end{equation*}
where $D^m\phi(u)$ denotes the $m$-th order Fr\'echet derivative of $\phi$. Note that the first order Fr\'echet derivative $D\phi$ is a bounded linear functional on $U$. According to Riesz representation theorem, there exists a unique element in $U$, still denoted by $D\phi(u)$, such that for any $h \in U$
\begin{equation}\label{eq3.2.1.1}
	D\phi(u)h = ( D\phi(u),h)_U,\quad |D\phi(u)h| \le |\phi|_{\mathcal{C}_b^1(U)}\|h\|_U.
\end{equation}

Let $\mathcal{D}=[0,1]$. Denote by $W^{k,p}$ $(k\ge 0,p\ge 1)$ the standard Sobolev spaces on $\mathcal{D}$, and simply write $H^k=W^{k,2}$. Especially, $\mathcal{H} = W^{0,2}(\mathcal{D}) = L^2(\mathcal{D})$ is the standard square integrable function with norm $\|\cdot\|$ and inner product $(\cdot,\cdot)$. The Sobolev embedding $W^{s,p}\hookrightarrow W^{r,q}$ holds for $s\ge r$ and $s-\frac{1}{p}\ge r-\frac{1}{q}$, cf. \cite{Brezis2001}. Let $V = L^{\infty}(\mathcal{D})$ be the space of essentially bounded functions with uniform norm $\|\cdot\|_V$.

Let $A =-\Delta:\mathrm{Dom}(A) = H_0^1 \cap H^2 \subset \mathcal{H} \to \mathcal{H}$ be a Laplacian operator with homogeneous Dirichlet boundary condition. 
Then, $A$ possesses a family of eigenvalues $\lambda_i = \pi^2i^2$ $(i\ge 1)$ with complete orthonormal eigenbases $\varphi_i(x)=\sqrt{2}\sin(i\pi x)$. 
For any $\alpha \in \mathbb{R}$, define a fractional power of $A$ by $\displaystyle A^{\alpha}v = \sum_{j=1}^{\infty}\lambda_j^\alpha(v,\varphi_j)\varphi_j$ and a space $\displaystyle\dot{H}^{\alpha} = \{v \in \mathcal{H}: \| v \|_{\alpha} =\| A^{\frac{\alpha}{2}}v\| < \infty\}$. Then $(\dot{H}^{\alpha},\| \cdot \|_{\alpha})$ is a Hilbert space. Especially, we have $\dot{H}^0 = \mathcal{H}$ and $\dot{H}^1 = H_0^1$.

The operator $-A$ generates an analytic semigroup $S(t) = e^{-tA}$ on $\mathcal{H}$. It is shown in \cite{Thomee2006} that for any $\alpha \ge 0$, there exists a constant $C>0$ such that
\begin{equation}\label{eq3.2.2}
	A^{\alpha}S(t) = S(t)A^{\alpha} \ \text{ on } \dot{H}^{2\alpha}  \text{ and } 	\|A^{\alpha}S(t)\|_{\mathcal{L}(\mathcal{H})} \le Ct^{-\alpha}, \quad t\in(0,T].
\end{equation}
Moreover, for any $\alpha\in[0,1]$, there exists a constant $C>0$ such that
\begin{equation}\label{eq3.2.3}
	\|A^{-\alpha}(I-S(t))\|_{\mathcal{L}(\mathcal{H})} \le Ct^{\alpha}, \quad t\in[0,T].
\end{equation}

Let $Q$ be a self-adjoint and strictly positive definite operator on $\mathcal{H}$ with eigenpairs $(q_j,\varphi_j)$ $(j=1,2,\cdots)$. Then, $Q$ commutes with $A$.
Define a Hilbert space $U_0 = Q^{\frac{1}{2}}(\mathcal{H}) \subset \mathcal{H}$ with scalar product $(u,v)_{U_0}=(Q^{-\frac{1}{2}}u,Q^{-\frac{1}{2}}v)$ and norm $\|u\|_{U_0}=\|Q^{-\frac{1}{2}}u\|$. Then, $\displaystyle\{Q^{\frac{1}{2}}\varphi_j\}_{j=1}^{\infty}$ is a complete orthogonal basis of $U_0$. For any $\alpha \ge 0$, denote by $\mathcal{L}_2^0 = \mathcal{L}_2(U_0,\dot{H}^{\alpha})$ the space of Hilbert-Schmidt operators from $U_0$ to $\dot{H}^{\alpha}$.

\subsection{Fractional Brownian motion}

In this section, we briefly introduce fBm, cf.\ \cite[Chapter 3]{HuYaozhong2008} and \cite[Section 2]{WangXiaojie2017}. Let $H\in(0,1)$, a real-valued fBm with Hurst parameter $H$ is a centered continuous Gaussian process $w^H=\{w^H(t)\}_{t\in[0,T]}$ with covariance function 
\begin{equation*}
	\mathbb{E}[w^H(s)w^H(t)] = \frac{1}{2}\big(s^{2H}+t^{2H}-|t-s|^{2H}\big).
\end{equation*}
If $H=\frac{1}{2}$, the real-valued fBm is nothing but the classical scalar Brownian motion; and if $H\neq \frac{1}{2}$, it is neither a Markov process nor a semimartingale.
According to \cite[Proposition 1.6]{Nourdin2012}, the fBm has H\"older continuous sample paths. If $H\in(\frac{1}{2},1)$, its covariance function satisfies
\begin{equation}\label{eq10.2.0}
	\frac{1}{2}\big(s^{2H}+t^{2H}-|t-s|^{2H}\big) = H(2H-1)\int_0^t\int_0^s|v-u|^{2H-2}dudv.
\end{equation}
The equality \eqref{eq10.2.0} is not valid when $H\in(0,\frac{1}{2}]$, since the kernel $|v-u|^{2H-2}$ is not integrable.  For simplifying notations, denote by $\alpha_H=H(2H-1)$ and
\begin{equation}\label{eq10.2.1}
	\phi(y)=\alpha_H|y|^{2H-2},\quad y\in\mathbb{R}.
\end{equation}
Define a square integrable kernel
\begin{equation*}
	K_H(t,s) = \Big(\frac{\alpha_H}{\mathcal{B}(2-2H,H-\frac{1}{2})}\Big)^{\frac{1}{2}}s^{\frac{1}{2}-H}\int_s^t(r-s)^{H-\frac{3}{2}}r^{H-\frac{1}{2}}dr,
\end{equation*}
where $\mathcal{B}(\cdot,\cdot)$ is the Beta function.
According to \cite{Nualart2006}, there exists a standard $\mathbb{R}$-valued Brownian motion $\beta(t)$ such that
\begin{equation}\label{eq10.2.3}
	w^H(t) = \int_0^tK_H(t,s)d\beta(s),\quad \forall\ t\in[0,T].
\end{equation}
Therefore, It\^o integral with respect to $w^H(t)$ can be defined through It\^o integral with respect to $\beta(t)$ and relationship \eqref{eq10.2.3}.

An $\mathcal{H}$-valued stochastic process $W^H = \{W^H(t)\}_{t\in[0,T]}$ is called an $\mathcal{H}$-valued $Q$-fBm if it satisfies
\begin{equation*}
	\mathbb{E}[(W^H(s),u)(W^H(t),v)] = \frac{1}{2}\big(s^{2H}+t^{2H}-|t-s|^{2H}\big)(Qu,v),\quad \forall u,v\in \mathcal{H}.
\end{equation*}
Let $\{w^H_j(t)\}_{j=1}^{\infty}$ be a sequence of independent real-valued fBms with the same Hurst parameter $H\in(\frac{1}{2},1)$. Then a $Q$-fBm can be expressed as
\begin{equation*}
	W^H(t)=\sum_{j=1}^{\infty}w_j^H(t)Q^{\frac{1}{2}}\varphi_j,\quad \forall t\in[0,T],
\end{equation*}
Define a Hilbert space $(\mathbb{H},(\cdot,\cdot)_{\mathbb{H}})$ as the closure of $\mathcal{L}_2^0$-valued stochastic processes on $[0,T]$ with inner product
\begin{equation*}
	(\Psi_1,\Psi_2)_{\mathbb{H}} = \int_0^T\int_0^T(\Psi_1(s),\Psi_2(t))_{\mathcal{L}_2^0}\phi(s-t)dsdt,\quad \forall \Psi_1,\Psi_2\in\mathbb{H}.
\end{equation*}
Then we define It\^o integral for $\Psi\in\mathbb{H}$ as 
\begin{equation}\label{eq10.2.4}
	\int_0^T\Psi(s)dW^H(s):= \sum_{j=1}^{\infty}\int_0^T\Psi(s)Q^{\frac{1}{2}}\varphi_jdw^H_j(s),
\end{equation}
which is an $\mathcal{H}$-valued centered Gaussian random variable.
Moreover, there holds the It\^o isometry
\begin{equation}\label{eq10.2.2}
	\mathbb{E}\Big[\Big\|\int_0^T\Psi(s)dW^H(s)\Big\|^2\Big] = \int_0^T\int_0^T(\Psi(s),\Psi(t))_{\mathcal{L}_2^0}\phi(s-t)dsdt.
\end{equation}

To end this section, we present the Kahane-Khintchine inequality for an $\mathcal{H}$-valued Gaussian random variable.

\begin{lemma}\label{l10.2.1}\cite[Corollary 4.13]{VanNeerven2008}
	Let $X$ be an $\mathcal{H}$-valued Gaussian random variable. Then for any $1\le p,q<\infty$, there exists a constant $C=C(p,q)>0$ such that
	\begin{equation*}
		\big(\mathbb{E}\|X\|^p\big)^{\frac{1}{p}} \le C\big(\mathbb{E}\|X\|^q\big)^{\frac{1}{q}}.
	\end{equation*}
\end{lemma}

\section{Stochastic Allen-Cahn equation driven by fBm and regularity estimates}
\label{Sect10.3}

In this section, we first describe a stochastic Allen-Cahn equation driven by fBm and introduce assumptions used in this paper. Then we investigate some regularity estimates of its solution. We emphasize that this paper only considers the case $H\in (\frac{1}{2}, 1)$ for the fBm.

Fix $T>0$ and consider a stochastic Allen-Cahn equation driven by fBm
\begin{equation}\label{eq10.1.1}
	\begin{aligned}
		dX(t)+A X(t)dt =&\ F(X(t))dt+dW^H(t),\ t\in (0,T],\\
		\quad X(0) =&\ X_0,
	\end{aligned}
\end{equation}
where $F:L^{6}(\mathcal{D})\to H$ is a Nemytskii operator defined by
\begin{equation*}
	F(u)(x) = f(u(x)) := u(x) - u^{3}(x),
	\quad x\in \mathcal{D},\ u\in L^{6}(\mathcal{D}),
\end{equation*}
and $W^H(t)$ is an $\mathcal{H}$-valued fBm with covariance $Q$.
We assume 

\begin{itemize}
	\item[(A1)] $Q\in\mathcal{L}(\mathcal{H})$ is a self-adjoint and strictly positive definite operator on $\mathcal{H}$ satisfying 
	\begin{equation*}
		\|A^{\frac{\gamma-1}{2}}Q^{\frac{1}{2}}\|_{\mathcal{L}_2(\mathcal{H})}<\infty,\quad \text{ for some }\gamma\in(0,1].
	\end{equation*}
	\item[(A2)] The initial value $X_0\in L^p(\Omega;\dot{H}^{2H+\gamma-1})\cap L^p(\Omega;V)$ for any integer $p\ge 1$.
\end{itemize}

Obviously, for any $x,y\in\mathbb{R}$, there holds
\begin{equation}\label{eq3.2.4}
	(f(x)-f(y))(x-y) = (x-y)^2(1-(x+\frac{y}{2})^2-\frac{3}{4}y^2) \le (x-y)^2.
\end{equation}
According to \cite{WangXiaojie2021,Larsson2015}, there exists a constant $C>0$ such that for all $u,v\in V$ and $w \in L^{6}(\mathcal{D})$,
\begin{equation}\label{eq3.2.5}
	\begin{aligned}
		& \|F(u)\|\le C(1+\|u\|^3_{L^6(\mathcal{D})}),\quad \|F(u)-F(v)\| \leq C(1+\|u\|_{V}^{2}+\|v\|_{V}^{2})\|u-v\|, \\
		& (F(u)-F(v),u-v) \le \|u-v\|^2,\quad ( DF(u)w,w) \le C\|w\|^2.
	\end{aligned}
\end{equation}
By the H\"older inequality, for any $u,v\in L^{6}(\mathcal{D})$,
\begin{equation}\label{eq3.2.5.0}
	\begin{aligned}
		&\ \|F(u)-F(v)\|_{L^{\frac{6}{5}}(\mathcal{D})} = \|(1-(u^2+uv+v^2))(u-v)\|_{L^{\frac{6}{5}}(\mathcal{D})}\\ 
		\le&\ \|1-(u^2+uv+v^2)\|_{L^{3}(\mathcal{D})}\|u-v\| \le C(1+\|u\|_{L^6(\mathcal{D})}^2+\|v\|_{L^6(\mathcal{D})}^2)\|u-v\|.
	\end{aligned}
\end{equation}
Moreover, there holds
\begin{equation}\label{eq3.2.5.1}
	\|DF(u)v\|_{L^1(\mathcal{D})} = \int_{\mathcal{D}}|(1-3u^2(x))v(x)|dx \le \|1-3u^2\|\cdot\|v\| \le C(1+\|u\|^2_{L^4(\mathcal{D})})\|v\|.
\end{equation}
Furthermore, for $w\in L^{6}(\mathcal{D})$,
\begin{equation}\label{eq3.2.5.2}
	\|D^2F(u)(v,w)\|_{L^1(\mathcal{D})} = \int_{\mathcal{D}}|6u(x)v(x)w(x)|dx \le C\|u\|_{L^4(\mathcal{D})}\|v\|\|w\|_{L^4(\mathcal{D})}.
\end{equation}

Define a stochastic convolution as 
\begin{equation}\label{eq10.3.1}
	\mathcal{O}_t = \int_0^tS(t-s)dW^H(s),\quad \forall \ t\in[0,T].	
\end{equation}
Then $\mathcal{O}_t\in L^p(\Omega;H)$ for all $p\ge 1$ and there exists a constant $C>0$, such that \cite[Proposition 3.7]{WangXiaojie2017}
\begin{equation}\label{eq10.3.2}
	\|\mathcal{O}_t\|_{L^2(\Omega;\dot{H}^{2H+\gamma-1})}\le C\|A^{\frac{\gamma-1}{2}}\|_{\mathcal{L}_2^0},\quad \forall \ t\in[0,T].
\end{equation}
Moreover, for any $0\le s<t\le T$ and $\delta\in[0,2H+\gamma-1]$, there exists a constant $C>0$, such that
\begin{equation}\label{eq10.3.3}
	\|\mathcal{O}_t-\mathcal{O}_s\|_{L^2(\Omega;\dot{H}^{\delta})} = \Big\|\int_s^tS(t-r)dW^H(r)\Big\|_{L^2(\Omega;\dot{H}^{\delta})} \le C(t-s)^{\frac{2H+\gamma-1-\delta}{2}}.
\end{equation}
Furthermore, there exists a constant $C=C(H)>0$ such that for any $\alpha\in[0,H]$ and $0<s\le t\le T$, cf.\ \cite[Lemma 3.6]{WangXiaojie2017}
\begin{equation}\label{eq10.3.4}
	\int_s^t\int_s^t\big(A^{\alpha}S(t-t_1)h,A^{\alpha}S(t-t_2)h\big)\phi(t_1-t_2)dt_1dt_2 \le C(t-s)^{2(H-\alpha)}\|h\|^2,\quad \forall h\in \mathcal{H}.
\end{equation}

Now, we prove a sharp regularity estimate for $\mathcal{O}_t$. Since the stochastic convolution is a centered Gaussian random variable but not a martingale, the Kahane–Khintchine inequality serves as a natural substitute for the Burkholder–Davis–Gundy inequality. The proof of the spatial regularity and temporal H\"older continuity rely on the Kahane-Khintchine formula of centered Gaussian variable.

\begin{lemma}\label{l10.3.1}
	Assume (A1) and $H\in (\frac{1}{2}, 1)$. Then for any $p\ge 1$, there exists a constant $C>0$ such that for any $t\in[0,T]$,
	\begin{equation*}
		\|\mathcal{O}_t\|_{L^{2p}(\Omega;\dot{H}^{2H+\gamma-1})} \le C\|A^{\frac{\gamma-1}{2}}\|_{\mathcal{L}_2^0}.
	\end{equation*}
	Moreover, for any $0\le s<t\le T$ and $\delta\in[0,2H+\gamma-1]$,
	\begin{equation*}
		\|\mathcal{O}_t-\mathcal{O}_s\|_{L^{2p}(\Omega;\dot{H}^{\delta})} \le C(t-s)^{\frac{2H+\gamma-1-\delta}{2}}.
	\end{equation*}
\end{lemma}

\begin{proof}
	First we investigate spatial regularity of $\mathcal{O}_t$.
	Denote by
	\begin{equation*}
		\Theta_t = \int_0^tA^{\frac{2H+\gamma-1}{2}}S(t-s)dW^H(s).
	\end{equation*}
	Then $\Theta_t$ is a centered Gaussian variable. By Lemma \ref{l10.2.1} and \eqref{eq10.3.2}, for any $p\ge 1$, we have 
	\begin{equation*}
		\|\Theta_t\|_{L^{2p}(\Omega;\mathcal{H})}^{2p} \le C(p)\|\Theta_t\|_{L^2(\Omega;\mathcal{H})}^{2p} \le C\|A^{\frac{\gamma-1}{2}}\|_{\mathcal{L}_2^0}^{2p}.
	\end{equation*}
	This implies the first assertion. 
	
	Now we study the temporal H\"older continuity of $\mathcal{O}_t$. Since $\mathcal{O}_{t}-\mathcal{O}_{s}:=\int_s^tS(t-r)dW^H(r)$ is a centered Gaussian variable, by Lemma \ref{l10.2.1} and \eqref{eq10.3.3}, we have for $\delta\in[0,2H+\gamma-1]$,
	\begin{align*}
		&\ \|\mathcal{O}_{t}-\mathcal{O}_{s}\|_{L^{2p}(\Omega;\dot{H}^{\delta})}^{2p} = \mathbb{E}\Big\|\int_s^tA^{\frac{\delta}{2}}S(t-r)dW^H(r)\Big\|^{2p}\\ 
		\le&\ C(p)\Big(\mathbb{E}\big\|\int_s^tA^{\frac{\delta}{2}}S(t-r)dW^H(r)\big\|^2\Big)^p \le C(t-s)^{p(2H+\gamma-1-\delta)}.
	\end{align*}
	This implies the second assertion.
\end{proof}

In the next lemma, we apply the technique in \cite[Lemma 3.1]{WangYibo2025} to investigate the boundedness of $\mathcal{O}_t$ in $L^{p}(\Omega;V)$-norm. The proof is based on Sobolev-Slobodeckij norm and the Gaussian nature of $\mathcal{O}_t$.

\begin{lemma}\label{l10.3.1.1}
	Assume (A1) and $H\in (\frac{1}{2}, 1)$. Then for any $p\ge 2$, there exists a constant $C>0$ such that for any $t\in[0,T]$,
	\begin{equation*}
		\|\mathcal{O}_t\|_{L^{p}(\Omega;V)} \le C.
	\end{equation*}
\end{lemma}

\begin{proof}
	For any $0<\beta<\frac{1}{4}$ and $p>\frac{1}{\beta}$, we have $p\beta>1$. By Sobolev embedding inequality $W^{\beta,p}(\mathcal{D})\hookrightarrow V$, we get
	\begin{equation*}
		\mathbb{E}\|\mathcal{O}_t\|^{p}_{V} \le C\mathbb{E}\|\mathcal{O}_t\|^{p}_{W^{\beta,p}(\mathcal{D})}.
	\end{equation*}
	Then by Sobolev-Slobodeckij norm, cf.\ \cite[(3.3.10)]{ZhangZhongqiang2017}, and Lemma \ref{l10.2.1}, we obtain
	\begin{align*}
		\mathbb{E}\|\mathcal{O}_t\|^{p}_{W^{\beta,p}(\mathcal{D})} =&\ \mathbb{E}\int_0^1|\mathcal{O}_t(x)|^{p}dx + \mathbb{E}\int_0^1\int_0^1\frac{|\mathcal{O}_t(x) - \mathcal{O}_t(y)|^{p}}{|x-y|^{1+\beta p}}dxdy\\
		=&\ \bigl(\mathbb{E}|Y|^{p}\bigr)\int_0^1\bigl(\mathbb{E}|\mathcal{O}_t(x)|^2\bigr)^{\frac{p}{2}}dx + \bigl(\mathbb{E}|Y|^{p}\bigr)\int_0^1\int_0^1\frac{\bigl(\mathbb{E}|\mathcal{O}_t(x) - \mathcal{O}_t(y)|^{2}\bigr)^{\frac{p}{2}}}{|x-y|^{1+\beta p}}dxdy,
	\end{align*}
	where $Y$ is a standard Gaussian random variable. By It\^o's isometry \eqref{eq10.2.2} and \eqref{eq10.3.4}, we get
	\begin{align*}
		\mathbb{E}|\mathcal{O}_t(x)|^{2} =&\ \mathbb{E}\Bigl|\sum_{j=1}^{\infty}\int_0^te^{-\lambda_j(t-s)}\varphi_j(x)dw_j^H(s)\Bigr|^2\\
		=&\ \sum_{j=1}^{\infty}|\varphi_j(x)|^2 \mathbb{E}\Bigl|\int_0^te^{-\lambda_j(t-s)}dw_j^H(s)\Bigr|^2\\
		=&\ \sum_{j=1}^{\infty}|\varphi_j(x)|^2 \mathbb{E}\int_0^t\int_0^te^{-\lambda_j(t-u)}e^{-\lambda_j(t-v)}\phi(u-v)dudv\\
		=&\ \sum_{j=1}^{\infty}\frac{|\varphi_j(x)|^2}{\lambda_j^{2H}} \mathbb{E}\int_0^t\int_0^t\bigl(A^HS(t-u)\varphi_k,A^HS(t-v)\varphi_k\bigr)\phi(u-v)dudv\\
		\le&\ C\sum_{j=1}^{\infty}\frac{1}{\lambda_j^{2H}}.
	\end{align*}
	Notice $2H>1$, then we have
	\begin{equation*}
		\int_0^1\bigl(\mathbb{E}|\mathcal{O}_t(x)|^2\bigr)^{\frac{p}{2}}dx \le C^{\frac{p}{2}} \Bigl(\sum_{j=1}^{\infty}\frac{1}{\lambda_j^{2H}}\Bigr)^{\frac{p}{2}} \le C.
	\end{equation*}
	Note that
	\begin{equation*}
		|\varphi_j(x)-\varphi_j(y)|^2 = 2|\sin(j\pi x)-\sin(j\pi y)|^{2-4\beta}|\sin(j\pi x)-\sin(j\pi y)|^{4\beta} \le 2^{3-4\beta}(j\pi)^{4\beta}|x-y|^{4\beta},
	\end{equation*}
	then we obtain
	\begin{equation*}
		\mathbb{E}|\mathcal{O}_t(x) - \mathcal{O}_t(y)|^{2} \le C\sum_{j=1}^{\infty}\frac{|\varphi_j(x)-\varphi_j(y)|^2}{\lambda_j^{2H}}
		\le C\sum_{j=1}^{\infty}\frac{2^{3-4\beta}(j\pi)^{4\beta}|x-y|^{4\beta}}{\lambda_j^{2H}}.
	\end{equation*}
	Notice that $4H-4\beta>1$, we have
	\begin{align*}
		&\ \int_0^1\int_0^1\frac{\bigl(\mathbb{E}|\mathcal{O}_t(x) - \mathcal{O}_t(y)|^{2}\bigr)^{\frac{p}{2}}}{|x-y|^{1+\beta p}}dxdy
		\le \int_0^1\int_0^1\frac{\bigl(C\sum_{j=1}^{\infty}\frac{2^{3-4\beta}(j\pi)^{4\beta}|x-y|^{4\beta}}{\lambda_j^{2H}}\bigr)^{\frac{p}{2}}}{|x-y|^{1+\beta p}}dxdy\\
		\le&\ C\Bigl(\sum_{j=1}^{\infty}\frac{j^{4\beta}}{\lambda_j^{2H}}\Bigr)^{\frac{p}{2}} \le C\Bigl(\sum_{j=1}^{\infty}\frac{1}{j^{4H-4\beta}}\Bigr)^{\frac{p}{2}} \le C.
	\end{align*}
	Therefore, we obtain
	\begin{equation*}
		\mathbb{E}\|\mathcal{O}_t\|^{p}_{V} \le C\mathbb{E}\|\mathcal{O}_t\|^{p}_{W^{\beta,p}(\mathcal{D})} \le C.
	\end{equation*}
	This completes the proof.
\end{proof}

Let $\mathcal{F}_t=\sigma\bigl(X_0,W^H(s):0\le s\le t\bigr)$ be a filtration generated by $X_0$ and fBm. Now we are ready to investigate the property and sharp space-time regularity estimates of the mild solution to \eqref{eq10.1.1}.

\begin{theorem}\label{t10.3.1}
	Assume (A1), (A2) and $H\in (\frac{1}{2}, 1)$. Then \eqref{eq10.1.1} possesses a unique mild solution adapted to $\mathcal{F}_t$ of the form
	\begin{equation}\label{eq10.3.6}
		X(t) = S(t)X_0 + \int_0^tS(t-s)F(X(s))ds + \mathcal{O}_t.
	\end{equation}
	Moreover, for any $p\ge 2$, there exists a constant $C>0$ such that
	\begin{equation*}
		\|X(t)\|_{L^{p}(\Omega;L^6(\mathcal{D}))} + \|X(t)\|_{L^{p}(\Omega;\dot{H}^{2H+\gamma-1})} \le C,\quad \forall \ t\in[0,T].
	\end{equation*}
	Furthermore, for any $0\le s<t\le T$ and $\delta\in[0,2H+\gamma-1]$,
	\begin{equation*}
		\|X(t)-X(s)\|_{L^{p}(\Omega;\dot{H}^{\delta})} \le C(t-s)^{\frac{2H+\gamma-1-\delta}{2}}.
	\end{equation*}
\end{theorem}

\begin{proof}
	Since $\mathcal{O}_t$ is well-defined in $L^{2p}(\Omega;\mathcal{H})$ for any $p\ge 1$, one can follow standard arguments as in \cite[Theorem 4.8]{DaPrato2004} to verify the existence and uniqueness of the mild solution to \eqref{eq10.1.1}. First, we study a priori estimates for the mild solution in $L^{2p}(\Omega;L^{6}(\mathcal{D}))$-norm. Taking $Y(t)=X(t)-\mathcal{O}_t$, then $Y(t)$ satisfies $Y(0)=X_0$ and 
	\begin{equation}\label{eq10.3.5}
		\frac{d}{dt}Y(t,x) + AY(t,x) = f(Y(t,x)+\mathcal{O}_t(x)).
	\end{equation}
	Applying integration by parts formula, we get
	\begin{align*}
		\int_{\mathcal{D}}AY(t,x)(Y(t,x))^{2q-1}dx =&\ \int_{\mathcal{D}}\nabla_x Y(t,x)\nabla_x[(Y(t,x))^{2q-1}]dx\\ 
		=&\ (2q-1)\int_{\mathcal{D}}(Y(t,x))^{2q-2}(\nabla_xY(t,x))^2dx,
	\end{align*}
	Testing \eqref{eq10.3.5} by $(Y(t,x))^{2q-1}$ and by Young's inequality $ab\le \frac{2q-1}{2q}a^{\frac{2q}{2q-1}} + \frac{1}{2q}b^{2q}$, we have
	\begin{align*}
		&\ \frac{1}{2q}\frac{d}{dt}\int_{\mathcal{D}}(Y(t,x))^{2q}dx + (2q-1)\int_{\mathcal{D}}(Y(t,x))^{2q-2}(\nabla_xY(t,x))^2dx\\
		=&\ \int_{\mathcal{D}}(Y(t,x))^{2q-1}[f(Y(t,x)+\mathcal{O}_t(x))-f(\mathcal{O}_t(x))]dx + \int_{\mathcal{D}}(Y(t,x))^{2q-1}f(\mathcal{O}_t(x))dx\\
		\le&\ \int_{\mathcal{D}}(Y(t,x))^{2q}dx + \int_{\mathcal{D}}(Y(t,x))^{2q-1}(\mathcal{O}_t(x)-\mathcal{O}^3_t(x))dx\\
		\le&\ \int_{\mathcal{D}}(Y(t,x))^{2q}dx + C\int_{\mathcal{D}}|Y(t,x)|^{2q-1}(1+|\mathcal{O}_t(x)|^3)dx\\
		\le&\ \int_{\mathcal{D}}(Y(t,x))^{2q}dx + C\Big(\int_{\mathcal{D}}|Y(t,x)|^{2q}dx\Big)^{\frac{2q-1}{2q}}\Big(\int_{\mathcal{D}}1+|\mathcal{O}_t(x)|^{6q}dx\Big)^{\frac{1}{2q}}\\
		\le&\ C\int_{\mathcal{D}}|Y(t,x)|^{2q}dx + C\int_{\mathcal{D}}1+|\mathcal{O}_t(x)|^{6q}dx.
	\end{align*}
	Here we have used the fact that $|\mathcal{O}_t(x)|\le 1+|\mathcal{O}_t(x)|^3$.
	Integrating over $[0,t]$ and noticing that $|Y(t,x)|^{2q-2}|\nabla_xY(t,x)|^2\ge 0$, we get
	\begin{equation*}
		\int_{\mathcal{D}}|Y(t,x)|^{2q}dx \le \int_{\mathcal{D}}|X_0(x)|^{2q}dx + C\int_0^t\int_{\mathcal{D}}|Y(s,x)|^{2q}dxds + C\int_0^t\int_{\mathcal{D}}1+|\mathcal{O}_s(x)|^{6q}dxds,
	\end{equation*}
	which implies
	\begin{equation*}
		\|Y(t)\|_{L^{2q}(\mathcal{D})}^{2q} \le C+\|X_0\|_{L^{2q}(\mathcal{D})}^{2q} + C\int_0^t\|Y(s)\|_{L^{2q}(\mathcal{D})}^{2q}ds + C\int_0^t\|\mathcal{O}_s\|_{L^{6q}(\mathcal{D})}^{6q}ds.
	\end{equation*}
	Choosing $q=3$ and $p\ge 3$, by the H\"older inequality, we have
	\begin{align*}
		&\ \mathbb{E}\|Y(t)\|^{2p}_{L^{6}(\mathcal{D})}\\ \le&\ 3^{\frac{p}{3}-1}\Big[\mathbb{E}(C+\|X_0\|_{L^{6}(\mathcal{D})}^{6})^{\frac{p}{3}} + \mathbb{E}\Big(\int_0^tC\|Y(s)\|_{L^{6}(\mathcal{D})}^{6}ds\Big)^{\frac{p}{3}} + \mathbb{E}\Big(\int_0^tC\|\mathcal{O}_s\|_{L^{18}(\mathcal{D})}^{18}ds\Big)^{\frac{p}{3}}\Big]\\
		\le&\ C + C\int_0^t\mathbb{E}\|Y(s)\|^{2p}_{L^{6}(\mathcal{D})}ds + C\int_0^t\mathbb{E}\|\mathcal{O}_s\|_{L^{18}(\mathcal{D})}^{6p}ds.
	\end{align*}
	From Gronwall's inequality and Lemma \ref{l10.3.1.1}, it follows that
	\begin{equation*}
		\mathbb{E}\|Y(t)\|^{2p}_{L^{6}(\mathcal{D})} \le C\big(1+\sup_{r\in[0,T]}\mathbb{E}\|\mathcal{O}_r\|_{L^{6p}(\Omega;L^{18}(\mathcal{D}))}^{6p}\big) \le C\big(1+\sup_{r\in[0,T]}C\mathbb{E}\|\mathcal{O}_r\|_{L^{6p}(\Omega;V)}^{6p}\big) \le C.
	\end{equation*}
	Thus we obtain
	\begin{equation}\label{eq10.3.12}
		\|X(t)\|_{L^{2p}(\Omega;L^6(\mathcal{D}))} \le \|Y(t)\|_{L^{2p}(\Omega;L^6(\mathcal{D}))} + \|\mathcal{O}_t\|_{L^{2p}(\Omega;L^6(\mathcal{D}))} \le C.
	\end{equation}
	
	Next, we estimate $X(t)$ in $L^{2p}(\Omega;\dot{H}^{2H+\gamma-1})$-norm. By \eqref{eq10.3.6}, we have
	\begin{align*}
		\|X(t)\|_{L^p(\Omega;\dot{H}^{2H+\gamma-1})} \le&\ \|S(t)X_0\|_{L^p(\Omega;\dot{H}^{2H+\gamma-1})}\\ 
		&\ + \underset{\Lambda(t)}{\underbrace{\int_0^t\|S(t-s)F(X(s))\|_{L^p(\Omega;\dot{H}^{2H+\gamma-1})}ds}} + \|\mathcal{O}_t\|_{L^p(\Omega;\dot{H}^{2H+\gamma-1})}.
	\end{align*}
	Noticing that $2H+\gamma-1<2$, by \eqref{eq3.2.5} and \eqref{eq10.3.12}, we get
	\begin{align*}
		\Lambda(t) =&\ \int_0^t\|A^{\frac{2H+\gamma-1}{2}}S(t-s)F(X(s))\|_{L^p(\Omega;\mathcal{H})}ds\\
		\le&\ \int_0^t\|A^{\frac{2H+\gamma-1}{2}}S(t-s)\|_{\mathcal{L}(\mathcal{H})}\|F(X(s))\|_{L^p(\Omega;\mathcal{H})}ds\\
		\le&\ \int_0^tC(t-s)^{-\frac{2H+\gamma-1}{2}}\cdot C(1+\|X(s)\|_{L^{3p}(\Omega;L^6(\mathcal{D}))}^3)ds \le C.
	\end{align*} 
	This together with Lemma \ref{l10.3.1} yields $\|X(t)\|_{L^p(\Omega;\dot{H}^{2H+\gamma-1})} \le C$.
	
	Finally, we investigate the H\"older regularity of the mild solution in time. For any $0\le s<t\le T$ and $\delta\in[0,2H+\gamma-1]$, by \eqref{eq3.2.2}, \eqref{eq3.2.3} and Lemma \ref{l10.3.1}, we have
	\begin{align*}
		&\ \|X(t)-X(s)\|_{L^p(\Omega;\dot{H}^{\delta})} 
		\le \|A^{\frac{\delta}{2}}(S(t-s)-I)X_0\|_{L^p(\Omega;\mathcal{H})}\\ 
		&\ + \int_s^t\|A^{\frac{\delta}{2}}S(t-r)\|_{\mathcal{L}(\mathcal{H})}\|F(X(r))\|_{L^p(\Omega;\mathcal{H})}ds + \|\mathcal{O}_t-\mathcal{O}_s\|_{L^p(\Omega;\dot{H}^{\delta})}\\
		\le&\ \|A^{\frac{\delta}{2}-\frac{2H+\gamma-1}{2}}(S(t-s)-I)A^{\frac{2H+\gamma-1}{2}}X_0\|_{L^p(\Omega;\mathcal{H})}\\ 
		&\ + \sup_{r\in[0,T]}\|F(X(r))\|_{L^p(\Omega;\mathcal{H})}\int_s^tC(t-r)^{-\frac{\delta}{2}}ds + C(t-s)^{\frac{2H+\gamma-1-\delta}{2}}\\
		\le&\ C(t-s)^{\frac{2H+\gamma-1-\delta}{2}}\|X_0\|_{L^p(\Omega;\dot{H}^{2H+\gamma-1})}\\ 
		&\ + C(1+\sup_{r\in[0,T]}\|X(r)\|^3_{L^{3p}(\Omega;L^6(\mathcal{D}))})\cdot C(t-s)^{\frac{2-\delta}{2}} + C(t-s)^{\frac{2H+\gamma-1-\delta}{2}}\\
		\le&\ C(t-s)^{\frac{2H+\gamma-1-\delta}{2}}.
	\end{align*}
	Thus the proof is completed.
\end{proof}

\section{Full discretization and a priori estimates}
\label{Sect10.4}

In this section, we apply a spectral Galerkin method and drift-implicit Euler scheme to construct a full-discretization to \eqref{eq10.1.1}, and then establish a priori estimates for the numerical solution.

\subsection{Spectral Galerkin method}

For any $N \ge 1$, let $H_N = \mathrm{Span}\{\varphi_1,\ldots,\varphi_N\}$ and $P_N:\mathcal{H} \to H_N$ be the orthogonal projection. Then $P_N A = A P_N$, cf.\ \cite{CaiMeng2023}.  
Define $A_N = A P_N : H_N \to H_N$, which generates an analytic semigroup $S_N(t) = e^{-t A_N}$ $(t \in [0,T])$ on $H_N$.  
According to \cite[(3.1)]{WangXiaojie2021}, for any $\alpha \ge 0$ and $p \ge 1$, there exists a constant $C > 0$ independent of $N$ such that  
\begin{equation}\label{eq3.3.1}
	\|(P_N - I) A^{-\alpha}\|_{\mathcal{L}(\mathcal{H})} \le C \lambda_N^{-\alpha}.
\end{equation}
Moreover, for any $\alpha \in [0,1]$, we have (cf.\ \cite[Lemma 3.1]{Shenjie2023})
\begin{equation}\label{eq3.3.3}
	\|A_N^{\alpha} S_N(t)\|_{\mathcal{L}(\mathcal{H})} \le C t^{-\alpha}.
\end{equation}

The spectral Galerkin approximation to \eqref{eq10.1.1} is to seek $X^{N}(t)\in H_N$ such that
\begin{equation}\label{eq10.4.3}
	\begin{aligned}
		dX^{N}(t) + A_{N}X^{N}(t)dt =&\ P_NF(X^{N}(t))dt + P_NdW^H(t),\ t\in (0,T],\\
		X^{N}(0) =&\ P_N X_0.
	\end{aligned}
\end{equation}
Its mild solution is given by
\begin{equation}\label{eq10.4.4}
	X^{N}(t) = S_N(t)P_NX_0 + \int_0^tS_N(t-s)P_NF(X^{N}(s))ds + \int_0^tS_N(t-s)P_NdW^H(s).
\end{equation}

\subsection{Full-discretization and a priori estimates}
For sufficiently small $\tau_0> 0$, take $K>0$ such that $\tau=\frac{T}{K}\in(0,\tau_0)$ is a time stepsize and $t_k=k\tau$ $(k=0,1,\cdots,K)$ is the uniform partition node of $[0,T]$. We apply a drift-implicit Euler method to \eqref{eq10.1.1} to set up a numerical scheme: seeking $X^N_{k}\in H_N$ $(k\ge 0)$ such that $X_0^N = P_NX_0$ and
\begin{equation}\label{eq7.3.5}
	X_{k+1}^N = X_k^N-\tau A_NX_{k+1}^N+\tau P_NF(X_{k+1}^N)+P_N\Delta W^H_k,
\end{equation}
where $\Delta W^H_k=W^H(t_{k+1})-W^H(t_k)$.

Define $S_{N,\tau} = (I+\tau A_N)^{-1}$, then
\begin{equation}\label{eq7.3.6}
	S_{N,\tau}=I-\tau A_NS_{N,\tau}.
\end{equation}
It is proved in \cite[Lemma 4.2]{QiRuisheng2019} that for any $\alpha\in[0,1]$, there exists a constant $C=C(\alpha)>0$ independent of both $\tau$ and $N$ such that
\begin{equation}\label{eq7.3.7}
	\begin{aligned}
		\|A^{-\alpha}(I-S_{N,\tau})\|_{\mathcal{L}(\mathcal{H})} \le&\ C\tau^{\alpha},\\
		\|A_N^{\alpha}S_{N,\tau}^kP_N\|_{\mathcal{L}(\mathcal{H})} \le&\ Ct_k^{-\alpha}.
	\end{aligned}
\end{equation}
Therefore, \eqref{eq7.3.5} can be equivalently rewritten as
\begin{equation}\label{eq7.3.8}
	X_{k+1}^N = S_{N,\tau}X_k^N +  \tau S_{N,\tau}P_NF(X_{k+1}^N) + S_{N,\tau}P_N\Delta W^H_k.
\end{equation}
By induction on $k\ge1$ in \eqref{eq7.3.8}, we obtain
\begin{equation}\label{eq7.3.11}
	X_{k+1}^N = S_{N,\tau}^{k+1}P_NX_0 + \tau\sum_{i=0}^{k}S_{N,\tau}^{k+1-i}P_NF(X_{i+1}^N) + \sum_{i=0}^{k}S_{N,\tau}^{k+1-i}P_N\Delta W^H_i.
\end{equation}
Define for $k\ge 0$,
\begin{equation}\label{eq7.3.5.1}
	\begin{aligned}
		Z_{k+1}^N =&\ \sum_{i=0}^{k}S_{N,\tau}^{k+1-i}P_N\Delta W^H_i,\quad Z_0^N=0,\\
		Y_{k+1}^N =&\ S_{N,\tau}Y_{k}^N + \tau P_NF(Y_{k+1}^N+Z_{k+1}^N),\quad Y_0^N=P_NX_0.
	\end{aligned}
\end{equation} 
Then \eqref{eq7.3.11} becomes $X_{k+1}^N = Y_{k+1}^N+Z_{k+1}^N$.

Define a continuous version of $S_{N,\tau}^{k}$ by $S_{N,\tau}(t) = S_{N,\tau}^{k}$ for $t\in[t_k,t_{k+1})$ $(0\le k\le K-1)$ and denote by $\mathbbm{1}_{[0,t)}$ the characteristic function of $[0,t)\subset [0,T]$. Then $Z_{k+1}^N$ can be reformulated as
\begin{equation*}
	Z_{k+1}^N = \int_0^T\mathbbm{1}_{[0,t_{k+1})}S_{N,\tau}(t_{k+1}-s)P_NdW^H(s).
\end{equation*}
Following a similar procedure as in proving Lemmas \ref{l10.3.1} and \ref{l10.3.1.1}, we can obtain for any $p\ge 1$, there exists a constant $C>0$ such that
\begin{equation}\label{eq10.4.2}
	\|Z_{k+1}^N\|_{L^{2p}(\Omega;\dot{H}^{2H+\gamma-1})} + \|Z_{k+1}^N\|_{L^{2p}(\Omega;V)} \le C,\quad \forall\ 0\le k\le K-1.
\end{equation}

In next lemma, we prove a priori estmate for the full-discretization.

\begin{lemma}
	Assume (A1), (A2) and $H\in (\frac{1}{2}, 1)$. Then the full discretization scheme \eqref{eq7.3.5} has a unique solution $\{X_k^N\}_{0\le k\le K}$ which is $\mathcal{F}_{t_k}$-adapted. Moreover, for any $p\ge 2$, there exists a constant $C>0$ independent of both $\tau$ and $N$, such that
	\begin{equation*}
		\|X_{k}^N\|_{L^{p}(\Omega;\mathcal{H})} \le C,\quad \forall\ 0\le k\le K.
	\end{equation*}
\end{lemma}

\begin{proof}
	For any fixed $0<\tau<1$ and $N\ge 1$, define a function $G_{N,\tau}:H_N\to H_N$ by $G_{N,\tau}(u) = u+\tau A_N u-\tau P_NF(u)$ for $u\in H_N$. Then by the Poincar\'e inequality and \eqref{eq3.2.5}, we have for all $u,v\in H_N$,
	\begin{align*}
		&\ \bigl(G_{N,\tau}(u)-G_{N,\tau}(v),u-v\bigr)\\ 
		=&\ \bigl(u-v,u-v\bigr) + \tau\bigl(A_N(u-v),u-v\bigr) - \tau\bigl(F(u)-F(v),u-v\bigr)\\
		\ge&\ \|u-v\|^2 + \tau\lambda_1\|u-v\|^2 - \tau\|u-v\|^2\\
		\ge&\ \|u-v\|^2.
	\end{align*}
	Then $G_{N,\tau}$ is invertible. According to \cite[Theorem C.2]{Stuart1996}, the implicit equation $G_{N,\tau}(u)=b$ for any $g\in H_N$ admits a unique solution $u=G_{N,\tau}^{-1}(b)$ in $H_N$, which means the full discretization scheme \eqref{eq7.3.5} has a unique solution $\{X_k^N\}_{0\le k\le K}$ which is $\mathcal{F}_{t_k}$-adapted.
	
	According to \eqref{eq7.3.5.1}, it is straightforward to verify $Y_{0}^N = P_NX_0$ and for $0\le k\le K-1$,
	\begin{equation*}
		Y_{k+1}^N - Y_{k}^N + \tau A_NY_{k+1}^N = \tau P_NF(Y_{k+1}^N + Z_{k+1}^N).
	\end{equation*}
	Taking inner product with respect to $Y_{k+1}^N$, we have
	\begin{equation*}
		(Y_{k+1}^N - Y_{k}^N, Y_{k+1}^N) + \tau (A_NY_{k+1}^N,Y_{k+1}^N) = \tau (P_NF(Y_{k+1}^N + Z_{k+1}^N),Y_{k+1}^N).
	\end{equation*}
	Noticing the fact  $(u-v,u) = \frac{1}{2}(\|u\|^2-\|v\|^2)+\frac{1}{2}\|u-v\|^2$, we get 
	\begin{equation*}
		(Y_{k+1}^N-Y_k^N,Y_{k+1}^N)
		= \frac{1}{2}(\|Y_{k+1}^N\|^2-\|Y_k^N\|^2) + \frac{1}{2}\|Y_{k+1}^N-Y_k^N\|^2 \ge \frac{1}{2}(\|Y_{k+1}^N\|^2-\|Y_k^N\|^2).
	\end{equation*}
	Note that $(A_NY_{k+1}^N,Y_{k+1}^N) = (A_N^{\frac{1}{2}}Y_{k+1}^N,A_N^{\frac{1}{2}}Y_{k+1}^N) = \|Y_{k+1}^N\|_1^2\ge 0$.
	From \eqref{eq3.2.5} and Young's inequality, it follows that
	\begin{align*}
		&\ (P_NF(Y_{k+1}^N + Z_{k+1}^N),Y_{k+1}^N) = (F(Y_{k+1}^N + Z_{k+1}^N)-F(Z_{k+1}^N),Y_{k+1}^N) + (F(Z_{k+1}^N),Y_{k+1}^N)\\
		\le&\ C\|Y_{k+1}^N\|^2 + \frac{1}{2}\|F(Z_{k+1}^N)\|^2 + \frac{1}{2}\|Y_{k+1}^N\|^2 \le C\|Y_{k+1}^N\|^2 + C(1+\|Z_{k+1}^N\|^6_{L^6(\mathcal{D})}).
	\end{align*}
	Summing these up yields
	\begin{equation*}
		\|Y_{k+1}^N\|^2-\|Y_k^N\|^2 \le C\tau\|Y_{k+1}^N\|^2 + C\tau(1+\|Z_{k+1}^N\|^6_{L^6(\mathcal{D})}).
	\end{equation*}
	Inductively for $k\ge 0$, we obtain 
	\begin{align*}
		\|Y_{k+1}^N\|^2 \le&\ \|P_NX_0\|^2 + C\tau\sum_{i=0}^k\|Y_{i+1}^N\|^2 + C\tau\sum_{i=0}^k(1+\|Z_{i+1}^N\|^6_{L^6(\mathcal{D})})\\
		\le&\ \|P_NX_0\|^2 + C\tau\sum_{i=0}^k\|Y_{i+1}^N\|^2 + C\tau\sum_{i=0}^k(1+C\|Z_{i+1}^N\|^6_{V})\\
		\le&\ \|P_NX_0\|^2 + C\tau\sum_{i=0}^k\|Y_{i+1}^N\|^2 + CT + C\tau\sum_{i=0}^k\|Z_{i+1}^N\|^6_{V}.
	\end{align*}
	By the H\"older inequality, we get for $p\ge 2$,
	\begin{align*}
		\|Y_{k+1}^N\|^{p} \le&\ C\|P_NX_0\|^{p} + C\tau^\frac{p}{2}k^{\frac{p}{2}-1}\sum_{i=1}^k\|Y_{i+1}^N\|^p + C + C\tau^\frac{p}{2}k^{\frac{p}{2}-1}\sum_{i=1}^k\|Z_{i+1}^N\|^{3p}_{V}\\
		=&\ C\|P_NX_0\|^{p} + C\tau T^{\frac{p}{2}-1}\sum_{i=1}^k\|Y_{i+1}^N\|^p + C + C\tau T^{\frac{p}{2}-1}\sum_{i=1}^k\|Z_{i+1}^N\|^{3p}_{V}.
	\end{align*}
	By \eqref{eq10.4.2}, we have
	\begin{align*}
		\mathbb{E}\|Y_{k+1}^N\|^{p} \le&\ C\mathbb{E}\|P_NX_0\|^{p} + C\tau \sum_{i=1}^k\mathbb{E}\|Y_{i+1}^N\|^p + C + C\tau\sum_{i=1}^k\mathbb{E}\|Z_{i+1}^N\|^{3p}_{V}\\
		\le&\ C + C\tau \sum_{i=1}^k\mathbb{E}\|Y_{i+1}^N\|^p.
	\end{align*}
	From a discrete Gronwall's inequality, it follows that
	\begin{equation*}
		\mathbb{E}\|Y_{k+1}^N\|^{p} \le C\cdot e^{C\tau k} \le C\cdot e^{CT} \le C.
	\end{equation*}
	Finally we obtain
	\begin{equation*}
		\|X_{k+1}^N\|_{L^p(\Omega;\mathcal{H})} \le \|Y_{k+1}^N\|_{L^p(\Omega;\mathcal{H})} + \|Z_{k+1}^N\|_{L^p(\Omega;\mathcal{H})} \le C,\quad \forall\ 0\le k\le K-1.
	\end{equation*}
	Thus the proof is completed.
\end{proof}

\section{$L^p$-strong convergence order}
\label{Sect10.5}

In this section, we will investigate the strong convergence order of the full discretization.
Define an error operator by $E_{N,\tau}(t) = S(t)-S_{N,\tau}(t)P_N$. According to \cite[Lemma 3.12]{Kruse2014}, for any $0\le \nu\le \mu\le 2$, there exists a constant $C>0$ independent of both $\tau$ and $N$ such that 
\begin{equation}\label{eq10.5.1}
	\|E_{N,\tau}(t)u\| \le C(\tau^{\frac{\mu}{2}}+\lambda_N^{-\frac{\mu}{2}})t^{-\frac{\mu-\nu}{2}}\|u\|_{\nu},\quad\forall\ u\in\dot{H}^{\nu},\ t\in(0,T].
\end{equation}

\begin{theorem}
	Assume (A1), (A2) and $H\in (\frac{1}{2}, 1)$. Then for any $p\ge 2$, there exists a constant $C>0$ independent of both $\tau$ and $N$ such that
	\begin{equation*}
		\|X(T)-X^N_K\|_{L^p(\Omega;\mathcal{H})} \le C(\tau^{\frac{2H+\gamma-1}{2}} + \lambda_N^{-\frac{2H+\gamma-1}{2}}).
	\end{equation*}
\end{theorem}

\begin{proof}
	Consider an auxiliary equation related to \eqref{eq7.3.5}
	\begin{equation}\label{eq10.5.2}
		\widetilde{X}^{N}_{k+1} = \widetilde{X}^{N}_{k} - \tau A_N\widetilde{X}^{N}_{k+1} + \tau P_NF(X(t_{k+1})) + P_N\Delta W^H_k,\quad 0\le k\le K-1,
	\end{equation}
	with initial value condition $\widetilde{X}^{N}_0 = P_NX_0$.
	Denote its solution by $\widetilde{X}^{N}_k$. According to \eqref{eq7.3.6}, we get
	\begin{equation}\label{eq10.5.2.1}
		\widetilde{X}^{N}_{k+1} = S_{N,\tau}\widetilde{X}^{N}_{k} + \tau S_{N,\tau}P_NF(X(t_{k+1})) + S_{N,\tau}P_N\Delta W^H_k.
	\end{equation}
	Inductively for $k\ge 0$ in \eqref{eq10.5.2.1}, we obtain
	\begin{equation}\label{eq10.5.3}
		\widetilde{X}_{k+1}^N = S_{N,\tau}^{k+1}P_NX_0 + \tau\sum_{i=0}^{k}S_{N,\tau}^{k+1-i}P_NF(X(t_{i+1})) + \sum_{i=0}^{k}S_{N,\tau}^{k+1-i}P_N\Delta W^H_i.
	\end{equation}
	By Sobolev embedding $\dot{H}^{\frac{1}{3}}\hookrightarrow L^6(\mathcal{D})$, \eqref{eq7.3.7}, \eqref{eq3.2.5}, \eqref{eq10.4.2} and Theorem \ref{t10.3.1}, we have
	\begin{equation}\label{eq10.5.4}
		\begin{aligned}
			&\ \|\widetilde{X}_{k+1}^N\|_{L^p(\Omega;L^6(\mathcal{D}))}\\
			\le&\ C\|S_{N,\tau}^{k+1}P_NX_0\|_{L^p(\Omega;L^6(\mathcal{D}))} + \tau\sum_{i=0}^{k}C\|S_{N,\tau}^{k+1-i}P_NF(X(t_{i+1}))\|_{L^p(\Omega;L^6(\mathcal{D}))} + C\|Z_k^N\|_{L^p(\Omega;L^6(\mathcal{D}))}\\
			\le&\ C\|S_{N,\tau}^{k+1}P_NX_0\|_{L^p(\Omega;V)} + \tau\sum_{i=0}^{k}C\|S_{N,\tau}^{k+1-i}P_NF(X(t_{i+1}))\|_{L^p(\Omega;\dot{H}^{\frac{1}{3}})} + C\|Z_k^N\|_{L^p(\Omega;V)}\\
			\le&\ C\|X_0\|_{L^p(\Omega;\dot{H}^{2H+\gamma-1})} + \tau\sum_{i=0}^{k}C\|A^{\frac{1}{6}}S_{N,\tau}^{k+1-i}P_NF(X(t_{i+1}))\|_{L^p(\Omega;\mathcal{H})} + C\\
			\le&\ C + \tau\sum_{i=0}^{k}Ct_{k+1-i}^{-\frac{1}{6}}C(1+\|X(t_{i+1})\|^3_{L^{3p}(\Omega;L^6(\mathcal{D}))}) + C\\
			\le&\ C + \tau\sum_{i=0}^{k}Ct_{k+1-i}^{-\frac{1}{3}}\cdot C \le C.
		\end{aligned} 
	\end{equation}
	Note that the strong error is decomposed into
	\begin{equation*}
		\|X(t_k)-X^N_k\|_{L^p(\Omega;\mathcal{H})} \le \|X(t_k)-\widetilde{X}^N_k\|_{L^p(\Omega;\mathcal{H})} + \|\widetilde{X}^N_k-X^N_k\|_{L^p(\Omega;\mathcal{H})}.
	\end{equation*}
	
	We first focus on $\|X(t_k)-\widetilde{X}^N_k\|_{L^p(\Omega;\mathcal{H})}$. By \eqref{eq10.5.2}, we get
	\begin{align*}
		&\ \|X(t_k)-\widetilde{X}^N_k\|_{L^p(\Omega;\mathcal{H})} \le \|(S(t_k)-S_{N,\tau}^{k}P_N)X_0\|_{L^p(\Omega;\mathcal{H})}\\
		&\ + \Big\|\int_0^{t_k}S(t_k-s)F(X(s))ds - \tau\sum_{i=0}^{k-1}S_{N,\tau}^{k+1-i}P_NF(X(t_{i+1}))\Big\|_{L^p(\Omega;\mathcal{H})}\\
		&\ + \big\|\mathcal{O}_{t_k} - \sum_{i=0}^{k-1}S_{N,\tau}^{k+1-i}P_N\Delta W^H_i\big\|_{L^p(\Omega;\mathcal{H})}\\
		=:&\ I_1 + I_2 + I_3.
	\end{align*}
	By \eqref{eq10.5.1}, we have
	\begin{align*}
		I_1 =&\ \|E_{N,\tau}(t_k)A^{-\frac{2H+\gamma-1}{2}}A^{\frac{2H+\gamma-1}{2}}X_0\|_{L^p(\Omega;\mathcal{H})}\\
		\le&\ C(\tau^{\frac{2H+\gamma-1}{2}}+\lambda_N^{-\frac{2H+\gamma-1}{2}})\|X_0\|_{L^p(\Omega;\dot{H}^{2H+\gamma-1})} \le C(\tau^{\frac{2H+\gamma-1}{2}}+\lambda_N^{-\frac{2H+\gamma-1}{2}}).
	\end{align*}
	To treat $I_2$, we decompose it into two terms as
	\begin{align*}
		I_2 \le&\ \Big\|\sum_{i=0}^{k-1}\int_{t_i}^{t_{i+1}}S(t_k-s)[F(X(s)) - F(X(t_{i+1}))]ds\Big\|_{L^p(\Omega;\mathcal{H})}\\
		&\ + \Big\|\sum_{i=0}^{k-1}\int_{t_i}^{t_{i+1}}[S(t_k-s) - S_{N,\tau}^{k+1-i}P_N]F(X(t_{i+1}))ds\Big\|_{L^p(\Omega;\mathcal{H})}\\
		=:&\ I_{21} + I_{22}.
	\end{align*}
	Notice that for $s\in[t_i,t_{i+1})$,
	\begin{align*}
		X(t_{i+1}) =&\ S(t_{i+1}-s)X(s) + \int_s^{t_{i+1}}S(t_{i+1}-r)F(X(r))dr\\
		&\ + \int_s^{t_{i+1}}S(t_{i+1}-r)dW^H(r).
	\end{align*}
	By second order Taylor expansion, we have
	\begin{align*}
		I_{21} \le&\ \Big\|\sum_{i=0}^{k-1}\int_{t_i}^{t_{i+1}}S(t_k-s)DF(X(s))(S(t_{i+1}-s)-I)X(s)ds\Big\|_{L^p(\Omega;\mathcal{H})}\\
		&\ + \Big\|\sum_{i=0}^{k-1}\int_{t_i}^{t_{i+1}}S(t_k-s)DF(X(s))\int_s^{t_{i+1}}S(t_{i+1}-r)F(X(r))drds\Big\|_{L^p(\Omega;\mathcal{H})}\\
		&\ + \Big\|\sum_{i=0}^{k-1}\int_{t_i}^{t_{i+1}}S(t_k-s)DF(X(s))\int_s^{t_{i+1}}S(t_{i+1}-r)dW^H(r)ds\Big\|_{L^p(\Omega;\mathcal{H})}\\
		&\ + \Big\|\sum_{i=0}^{k-1}\int_{t_i}^{t_{i+1}}S(t_k-s)R_F(X(s),X(t_{i+1}))ds\Big\|_{L^p(\Omega;\mathcal{H})}\\
		=:&\ I_{21}^1 + I_{21}^2 + I_{21}^3 + I_{21}^4.
	\end{align*}
	Here the remainder term $R_F$ is given by
	\begin{align*}
		R_F(X(s),X(t_{i+1})) =&\ \int_0^1D^2F\big(X(s)+\theta(X(t_{i+1})-X(s))\big)\\
		&\ \big(X(t_{i+1})-X(s),X(t_{i+1})-X(s)\big)(1-\theta)d\theta.
	\end{align*}
	By \eqref{eq3.2.5.1}, \eqref{eq3.2.2}, \eqref{eq3.2.3}, Sobolev embedding $L^1(\mathcal{D})\hookrightarrow \dot{H}^{-1}$, the H\"older inequality and Theorem \ref{t10.3.1}, we have
	\begin{align*}
		&\ I_{21}^1 \le \sum_{i=0}^{k-1}\int_{t_i}^{t_{i+1}}\|S(t_k-s)A^{\frac{1}{2}}A^{-\frac{1}{2}}DF(X(s))(S(t_{i+1}-s)-I)X(s)\|_{L^p(\Omega;\mathcal{H})}ds\\
		\le&\ \sum_{i=0}^{k-1}\int_{t_i}^{t_{i+1}}C(t_k-s)^{-\frac{1}{2}}\cdot C\Big\|\big\|DF(X(s))(S(t_{i+1}-s)-I)X(s)\big\|_{L^1(\mathcal{D})}\Big\|_{L^p(\Omega;\mathbb{R})}ds\\
		\le&\ \sum_{i=0}^{k-1}\int_{t_i}^{t_{i+1}}C(t_k-s)^{-\frac{1}{2}}\cdot \Big\|C(1+\|X(s)\|^2_{L^4(\mathcal{D})})\cdot\|(S(t_{i+1}-s)-I)X(s)\|\Big\|_{L^p(\Omega;\mathbb{R})}ds\\
		\le&\ \sum_{i=0}^{k-1}\int_{t_i}^{t_{i+1}}C(t_k-s)^{-\frac{1}{2}}\cdot C(1+\|X(s)\|^2_{L^{2p}(\Omega;L^4(\mathcal{D}))})\\
		&\ \quad\quad\quad \cdot\|(S(t_{i+1}-s)-I)A^{-\frac{2H+\gamma-1}{2}}A^{\frac{2H+\gamma-1}{2}}X(s)\|_{L^{2p}(\Omega;\mathcal{H})}ds\\
		\le&\ \sum_{i=0}^{k-1}\int_{t_i}^{t_{i+1}}C(t_k-s)^{-\frac{1}{2}}\cdot C\cdot\|(S(t_{i+1}-s)-I)A^{-\frac{2H+\gamma-1}{2}}\|_{\mathcal{L}(\mathcal{H})}\|X(s)\|_{L^{2p}(\Omega;\dot{H}^{2H+\gamma-1})}ds\\
		\le&\ C\tau^{\frac{2H+\gamma-1}{2}}\int_0^{t_k}(t_k-s)^{-\frac{1}{2}}ds = C\tau^{\frac{2H+\gamma-1}{2}}\cdot 2t_{k}^{\frac{1}{2}} \le C\tau^{\frac{2H+\gamma-1}{2}}\cdot 2T^{\frac{1}{2}} \le C\tau^{\frac{2H+\gamma-1}{2}}.
	\end{align*}
	Noticing \eqref{eq3.2.5} and Theorem \ref{t10.3.1}, we have
	\begin{align*}
		&\ I_{21}^2 \le \sum_{i=0}^{k-1}\int_{t_i}^{t_{i+1}}\!\!\int_s^{t_{i+1}}\!\!\|S(t_k-s)A^{\frac{1}{2}}A^{-\frac{1}{2}}DF(X(s))S(t_{i+1}-r)F(X(r))\|_{L^p(\Omega;\mathcal{H})}drds\\
		\le&\ \sum_{i=0}^{k-1}\int_{t_i}^{t_{i+1}}\!\!\int_s^{t_{i+1}}\!\!C(t_k-s)^{-\frac{1}{2}}\cdot C\Big\|\|DF(X(s))S(t_{i+1}-r)F(X(r))\|_{L^1(\mathcal{D})}\Big\|_{L^p(\Omega;\mathbb{R})}drds\\
		\le&\ \sum_{i=0}^{k-1}\int_{t_i}^{t_{i+1}}\!\!\int_s^{t_{i+1}}\!\!C(t_k-s)^{-\frac{1}{2}}\cdot \Big\|C(1+\|X(s)\|_{L^4(\mathcal{D})}^2)\cdot\|S(t_{i+1}-r)F(X(r))\|\Big\|_{L^p(\Omega;\mathbb{R})}drds\\
		\le&\ \sum_{i=0}^{k-1}\int_{t_i}^{t_{i+1}}\!\!\int_s^{t_{i+1}}\!\!C(t_k-s)^{-\frac{1}{2}}\cdot C(1+\|X(s)\|_{L^{2p}(\Omega;L^4(\mathcal{D}))}^2)\cdot C\|F(X(r))\|_{L^{2p}(\Omega;\mathcal{H})}drds\\
		\le&\ \sum_{i=0}^{k-1}\int_{t_i}^{t_{i+1}}\!\!\int_s^{t_{i+1}}\!\!C(t_k-s)^{-\frac{1}{2}}\cdot C\cdot C\big(1+\|X(r)\|^3_{L^{6p}(\Omega;L^6(\mathcal{D}))}\big)drds\\
		\le&\ C\tau\int_0^{t_k}(t_k-s)^{-\frac{1}{2}}ds \le C\tau.
	\end{align*}
	Since $\int_s^{t_{i+1}}S(t_{i+1}-r)dW^H(r)$ is a centered Gaussian variable, by Sobolev embedding $L^1(\mathcal{D})\hookrightarrow \dot{H}^{-1}$, \eqref{eq3.2.5.1}, the H\"older inequality, Lemma \ref{l10.2.1}, \eqref{eq10.3.4}, \eqref{eq3.2.2}, \eqref{eq3.2.3}, Theorem \ref{t10.3.1} and \eqref{eq10.2.2}, we have
	\begin{align*}
		&\ I_{21}^3 \le \sum_{i=0}^{k-1}\int_{t_i}^{t_{i+1}}\|A^{\frac{1}{2}}S(t_k-s)A^{-\frac{1}{2}}DF(X(s))\int_s^{t_{i+1}}S(t_{i+1}-r)dW^H(r)\|_{L^p(\Omega;\mathcal{H})}ds\\
		\le&\ \sum_{i=0}^{k-1}\int_{t_i}^{t_{i+1}}\|A^{\frac{1}{2}}S(t_k-s)\|_{\mathcal{L}(\mathcal{H})}\Big(\mathbb{E}\Big\|DF(X(s))\int_s^{t_{i+1}}S(t_{i+1}-r)dW^H(r)\Big\|^p_{-1}\Big)^{\frac{1}{p}}ds\\
		\le&\ \sum_{i=0}^{k-1}\int_{t_i}^{t_{i+1}}C(t_k-s)^{-\frac{1}{2}}\Big(C\mathbb{E}\Big\|DF(X(s))\int_s^{t_{i+1}}S(t_{i+1}-r)dW^H(r)\Big\|^p_{L^1(\mathcal{D})}\Big)^{\frac{1}{p}}ds\\
		\le&\ \sum_{i=0}^{k-1}\int_{t_i}^{t_{i+1}}C(t_k-s)^{-\frac{1}{2}}\Big(\mathbb{E}\Big[C\big(1+\|X(s)\|^2_{L^4(\mathcal{D})}\big)^p\Big\|\int_s^{t_{i+1}}S(t_{i+1}-r)dW^H(r)\Big\|^p\Big]\Big)^{\frac{1}{p}}ds\\
		\le&\ \sum_{i=0}^{k-1}\int_{t_i}^{t_{i+1}}C(t_k-s)^{-\frac{1}{2}}\cdot C(1+\|X(s)\|^2_{L^{2p}(\Omega;L^4(\mathcal{D}))})\Big(\mathbb{E}\big\|\int_s^{t_{i+1}}S(t_{i+1}-r)dW^H(r)\big\|^{2p}\Big)^{\frac{1}{2p}}ds\\
		\le&\ \sum_{i=0}^{k-1}\int_{t_i}^{t_{i+1}}C(t_k-s)^{-\frac{1}{2}}\cdot C(p)\Big(\mathbb{E}\big\|\int_s^{t_{i+1}}S(t_{i+1}-r)A^{-\frac{\gamma-1}{2}}A^{\frac{\gamma-1}{2}}dW^H(r)\big\|^2\Big)^{\frac{1}{2}}ds\\
		\le&\ \sum_{i=0}^{k-1}\int_{t_i}^{t_{i+1}}C(t_k-s)^{-\frac{1}{2}}\Big(\int_s^{t_{i+1}}\!\!\!\int_s^{t_{i+1}}\big(S(t_{i+1}-u)A^{-\frac{\gamma-1}{2}}A^{\frac{\gamma-1}{2}},\\
		&\ \quad\quad\quad\quad\quad\quad\quad\quad S(t_{i+1}-r)A^{-\frac{\gamma-1}{2}}A^{\frac{\gamma-1}{2}}\big)_{\mathcal{L}_2^0}\phi(u-r)dudr\Big)^{\frac{1}{2}}ds \\
		\le&\ \sum_{i=0}^{k-1}\int_{t_i}^{t_{i+1}}C(t_k-s)^{-\frac{1}{2}}\cdot\Big(\int_s^{t_{i+1}}\!\!\!\int_s^{t_{i+1}}C(t_{i+1}-u)^{\frac{\gamma-1}{2}}\|A^{\frac{\gamma-1}{2}}\|_{\mathcal{L}_2^0}\\
		&\ \quad\quad\quad\quad\quad\quad\quad\quad\cdot C(t_{i+1}-r)^{\frac{\gamma-1}{2}}\|A^{\frac{\gamma-1}{2}}\|_{\mathcal{L}_2^0}\phi(u-r)dudr\Big)^{\frac{1}{2}}ds\\
		\le&\ \sum_{i=0}^{k-1}\int_{t_i}^{t_{i+1}}C(t_k-s)^{-\frac{1}{2}}\cdot\Big(C\int_s^{t_{i+1}}(t_{i+1}-u)^{\gamma-1}(u-s)^{2H-1}du\Big)^{\frac{1}{2}}ds\\
		\le&\ \sum_{i=0}^{k-1}\int_{t_i}^{t_{i+1}}C(t_k-s)^{-\frac{1}{2}}\cdot C\tau^{\frac{2H+\gamma-1}{2}}ds \le C\tau^{\frac{2H+\gamma-1}{2}}.
	\end{align*}
	By \eqref{eq3.2.5.2}, Theorem \ref{t10.3.1}, Sobolev embedding $L^1(\mathcal{D})\hookrightarrow \dot{H}^{-1}$ and $\dot{H}^{\frac{1}{3}}\hookrightarrow L^4(\mathcal{D})$, we obtain 
	\begin{align*}
		&\ I_{21}^4 \le \sum_{i=0}^{k-1}\int_{t_i}^{t_{i+1}}\|S(t_k-s)A^{\frac{1}{2}}A^{-\frac{1}{2}}R_F(X(s),X(t_{i+1}))\|_{L^p(\Omega;\mathcal{H})}ds\\ 
		\le&\ \sum_{i=0}^{k-1}\int_{t_i}^{t_{i+1}}C(t_k-s)^{-\frac{1}{2}}\|R_F(X(s),X(t_{i+1}))\|_{L^p(\Omega;L^1(\mathcal{D}))}ds\\
		\le&\ \sum_{i=0}^{k-1}\int_{t_i}^{t_{i+1}}C(t_k-s)^{-\frac{1}{2}}\int_0^1\Big\|\big\|D^2F\big(X(s)+\theta(X(t_{i+1})-X(s))\big)\\
		&\ \quad \big(X(t_{i+1})-X(s),X(t_{i+1})-X(s)\big)\big\|_{L^1(\mathcal{D})}(1-\theta)\Big\|_{L^p(\Omega;\mathbb{R})}d\theta ds\\
		\le&\ \sum_{i=0}^{k-1}\int_{t_i}^{t_{i+1}}C(t_k-s)^{-\frac{1}{2}}\int_0^1\Big\|C\big[(1-\theta)\|X(s)\|_{L^4(\mathcal{D})}+\theta\|X(t_{i+1})\|_{L^4(\mathcal{D})}\big]\\
		&\ \quad\cdot \|X(t_{i+1})-X(s)\|\cdot\|X(t_{i+1})-X(s)\|_{L^4(\mathcal{D})}\Big\|_{L^p(\Omega;\mathbb{R})}d\theta ds\\
		\le&\ \sum_{i=0}^{k-1}\int_{t_i}^{t_{i+1}}C(t_k-s)^{-\frac{1}{2}}\cdot\big[\|X(s)\|_{L^{2p}(\Omega;L^4(\mathcal{D}))}+\|X(t_{i+1})\|_{L^{2p}(\Omega;L^4(\mathcal{D}))}\big]\\
		&\ \quad\cdot \|X(t_{i+1})-X(s)\|_{L^{4p}(\Omega;\mathcal{H})}\cdot\|X(t_{i+1})-X(s)\|_{L^{4p}(\Omega;L^{4}(\mathcal{D}))}ds\\
		\le&\ \sum_{i=0}^{k-1}\int_{t_i}^{t_{i+1}}C(t_k-s)^{-\frac{1}{2}}\|X(t_{i+1})-X(s)\|_{L^{4p}(\Omega;\mathcal{H})}\cdot C\|X(t_{i+1})-X(s)\|_{L^{4p}(\Omega;\dot{H}^{\frac{1}{3}})}ds\\
		\le&\ \int_0^{t_k}(t_k-s)^{-\frac{1}{2}}\cdot C\tau^{\frac{2H+\gamma-1}{2}}\cdot C\tau^{\frac{2H+\gamma-1-\frac{1}{3}}{2}}ds \le C\tau^{\frac{2H+\gamma-1}{2}}.
	\end{align*}
	Hence we have
	\begin{equation*}
		I_{21} \le I_{21}^1 + I_{21}^2 + I_{21}^3 + I_{21}^4 \le C\tau^{\frac{2H+\gamma-1}{2}}.
	\end{equation*}
	By \eqref{eq10.5.1}, \eqref{eq3.2.5} and Theorem \ref{t10.3.1}, we have
	\begin{align*}
		I_{22} 
		\le&\ \sum_{i=0}^{k-1}\int_{t_i}^{t_{i+1}}\|E_{N,\tau}(t_k-s)F(X(t_{i+1}))\|_{L^p(\Omega;\mathcal{H})}ds\\
		\le&\ \sum_{i=0}^{k-1}\int_{t_i}^{t_{i+1}}C(\tau^{\frac{2H+\gamma-1}{2}}+\lambda_N^{-\frac{2H+\gamma-1}{2}})(t_k-s)^{-\frac{2H+\gamma-1}{2}}\|F(X(t_{i+1}))\|_{L^{p}(\Omega;\mathcal{H})}ds\\
		\le&\ \sum_{i=0}^{k-1}\int_{t_i}^{t_{i+1}}C(\tau^{\frac{2H+\gamma-1}{2}}+\lambda_N^{-\frac{2H+\gamma-1}{2}})(t_k-s)^{-\frac{2H+\gamma-1}{2}}C\big(1+\|X(t_{i+1})\|^3_{L^{3p}(\Omega;L^6(\mathcal{D}))}\big)ds\\
		\le&\ \int_{0}^{t_k}C(\tau^{\frac{2H+\gamma-1}{2}}+\lambda_N^{-\frac{2H+\gamma-1}{2}})(t_k-s)^{-\frac{2H+\gamma-1}{2}}ds \le C(\tau^{\frac{2H+\gamma-1}{2}}+\lambda_N^{-\frac{2H+\gamma-1}{2}}).
	\end{align*}
	Since $\int_0^{t_k}E_{N,\tau}(t_k-s)dW^H(s)$ is a centered Gaussian variable, according to \eqref{eq10.5.1}, Lemma \ref{l10.2.1} and It\^o isometry \eqref{eq10.2.2}, we get
	\begin{align*}
		I_3 =&\ \big\|\mathcal{O}_{t_k} - \sum_{i=0}^{k-1}S_{N,\tau}^{k+1-i}P_N\Delta W^H_i\big\|_{L^p(\Omega;\mathcal{H})} = \Big(\mathbb{E}\big\|\int_0^{t_k}E_{N,\tau}(t_k-s)dW^H(s)\big\|^p\Big)^\frac{1}{p}\\
		\le&\ C(p)\Big(\mathbb{E}\big\|\int_0^{t_k}E_{N,\tau}(t_k-s)dW^H(s)\big\|^2\Big)^{\frac{1}{2}}\\
		=&\ C\Big(\int_0^{t_k}\int_0^{t_k}\big(E_{N,\tau}(t_k-s)A^{-\frac{\gamma-1}{2}}A^{\frac{\gamma-1}{2}},E_{N,\tau}(t_k-t)A^{-\frac{\gamma-1}{2}}A^{\frac{\gamma-1}{2}}\big)_{\mathcal{L}_2^0}\phi(s-t)dsdt\Big)^\frac{1}{2}\\
		\le&\ C\Big(\int_0^{t_k}\int_0^{t_k}C(\tau^{\frac{2H+\gamma-1}{2}}+\lambda_N^{-\frac{2H+\gamma-1}{2}})(t_k-s)^{\frac{\gamma-1}{2}}\cdot \|A^{\frac{\gamma-1}{2}}\|_{\mathcal{L}_2^0}\\
		&\ \quad \cdot C(\tau^{\frac{2H+\gamma-1}{2}}+\lambda_N^{-\frac{2H+\gamma-1}{2}})(t_k-t)^{\frac{\gamma-1}{2}}\cdot \|A^{\frac{\gamma-1}{2}}\|_{\mathcal{L}_2^0}\cdot|s-t|^{2H-2}dsdt\Big)^{\frac{1}{2}}\\
		\le&\ C(\tau^{\frac{2H+\gamma-1}{2}}+\lambda_N^{-\frac{2H+\gamma-1}{2}})\cdot \Big(\int_0^{t_k}\int_0^{t_k}(t_k-s)^{\frac{\gamma-1}{2}}(t_k-t)^{\frac{\gamma-1}{2}}|s-t|^{2H-2}dsdt\Big)^{\frac{1}{2}}\\
		=&\ C(\tau^{\frac{2H+\gamma-1}{2}}+\lambda_N^{-\frac{2H+\gamma-1}{2}})\cdot\Big(C(H,\gamma)t_k^{2H+\gamma-1}\Big)^{\frac{1}{2}} \le C(\tau^{\frac{2H+\gamma-1}{2}}+\lambda_N^{-\frac{2H+\gamma-1}{2}}),
	\end{align*}
	where $C(H,\gamma) = \frac{2}{2H+2\gamma-1}\beta(2\gamma,2H)\beta(2\gamma,1)<\infty$.
	Thus we obtain
	\begin{equation}\label{eq10.5.5}
		\|X(t_k)-\widetilde{X}^N_k\|_{L^p(\Omega;\mathcal{H})} \le I_1+I_2+I_3 \le C(\tau^{\frac{2H+\gamma-1}{2}}+\lambda_N^{-\frac{2H+\gamma-1}{2}}).
	\end{equation}
	
	Next we turn to investigate $\|\widetilde{X}^N_k-X^N_k\|_{L^p(\Omega;\mathcal{H})}$. Define an error function $\widetilde{e}_k = \widetilde{X}^N_k-X^N_k$. Then $\widetilde{e}_0 = 0$ and $\widetilde{e}_{k}$ satisfies a difference equation
	\begin{equation*}
		\widetilde{e}_{k+1} - \widetilde{e}_{k} = -\tau A_N\widetilde{e}_{k+1} + \tau P_N\big(F(X(t_{k+1}))-F(X^N_{k+1})\big).
	\end{equation*}
	Testing above equation by $\widetilde{e}_{k+1}$, we get
	\begin{equation*}
		(\widetilde{e}_{k+1} - \widetilde{e}_{k}, \widetilde{e}_{k+1}) = -\tau (A_N\widetilde{e}_{k+1},\widetilde{e}_{k+1}) + \tau \big(P_N\big(F(X(t_{k+1}))-F(X^N_{k+1})\big),\widetilde{e}_{k+1}\big).
	\end{equation*}
	Note that 
	\begin{align*}
		(\widetilde{e}_{k+1} - \widetilde{e}_{k}, \widetilde{e}_{k+1}) =&\ \frac{1}{2}(\|\widetilde{e}_{k+1}\|^2 - \|\widetilde{e}_{k}\|^2)+\frac{1}{2}\|\widetilde{e}_{k+1} - \widetilde{e}_{k}\|^2\ge \frac{1}{2}(\|\widetilde{e}_{k+1}\|^2 - \|\widetilde{e}_{k}\|^2),\\
		(A_N\widetilde{e}_{k+1},\widetilde{e}_{k+1}) =&\ (A_N^{\frac{1}{2}}\widetilde{e}_{k+1},A_N^{\frac{1}{2}}\widetilde{e}_{k+1}) = \|\widetilde{e}_{k+1}\|_1^2\ge 0,
	\end{align*}
	then we get
	\begin{align*}
		&\ \|\widetilde{e}_{k+1}\|^2 - \|\widetilde{e}_{k}\|^2 + 2\tau\|\widetilde{e}_{k+1}\|_1^2\\ 
		\le&\ 2\tau\big(\big(F(X(t_{k+1}))-F(\widetilde{X}^N_{k+1})\big),\widetilde{e}_{k+1}\big) + 2\tau\big(\big(F(\widetilde{X}^N_{k+1})-F(X^N_{k+1})\big),\widetilde{e}_{k+1}\big).
	\end{align*}
	By \eqref{eq3.2.5.0}, Sobolev embedding $L^{\frac{6}{5}}(\mathcal{D})\hookrightarrow \dot{H}^{-1}$ and the H\"older inequality with $\frac{5}{6}=\frac{1}{2}+\frac{1}{3}$, we have
	\begin{align*}
		&\ \|\widetilde{e}_{k+1}\|^2 - \|\widetilde{e}_{k}\|^2 + 2\tau\|\widetilde{e}_{k+1}\|_1^2\\ 
		\le&\ 2\tau\big(A^{-\frac{1}{2}}\big(F(X(t_{k+1}))-F(\widetilde{X}^N_{k+1})\big),A^{\frac{1}{2}}\widetilde{e}_{k+1}\big) + 2\tau C\|\widetilde{e}_{k+1}\|^2\\
		\le&\ \tau\|F(X(t_{k+1}))-F(\widetilde{X}^N_{k+1})\|_{-1}^2 + \tau\|\widetilde{e}_{k+1}\|^2_1 + 2\tau C\|\widetilde{e}_{k+1}\|^2\\
		\le&\ C\tau\|F(X(t_{k+1}))-F(\widetilde{X}^N_{k+1})\|_{L^{\frac{6}{5}}(\mathcal{D})}^2 + \tau\|\widetilde{e}_{k+1}\|^2_1 + 2\tau C\|\widetilde{e}_{k+1}\|^2\\
		\le&\ C\tau\|X(t_{k+1})-\widetilde{X}^N_{k+1}\|^2(1+\|X(t_{k+1})\|_{L^6(\mathcal{D})}^4+\|\widetilde{X}^N_{k+1}\|_{L^6(\mathcal{D})}^4) + \tau\|\widetilde{e}_{k+1}\|^2_1 + 2\tau C\|\widetilde{e}_{k+1}\|^2.
	\end{align*}
	Inductively on $k\ge 1$, we obtain
	\begin{align*}
		\|\widetilde{e}_{k+1}\|^2 \le \sum_{i=0}^kC\tau\|X(t_{i+1})-\widetilde{X}^N_{i+1}\|^2(1+\|X(t_{i+1})\|_{L^6(\mathcal{D})}^4+\|\widetilde{X}^N_{i+1}\|_{L^6(\mathcal{D})}^4) + \sum_{i=0}^kC\tau\|\widetilde{e}_{i+1}\|^2.
	\end{align*}
	Thus for $p\ge2$,
	\begin{align*}
		&\ \|\widetilde{e}_{k+1}\|^{p}\\ \le&\ C\tau^{\frac{p}{2}}2^{\frac{p}{2}-1}(k+1)^{\frac{p}{2}-1}\sum_{i=0}^k\|X(t_{i+1})-\widetilde{X}^N_{i+1}\|^{p}\cdot3^{\frac{p}{2}-1}(1+\|X(t_{i+1})\|_{L^6(\mathcal{D})}^{2p}+\|\widetilde{X}^N_{i+1}\|_{L^6(\mathcal{D})}^{2p})\\ 
		&\ + C\tau^{\frac{p}{2}}2^{\frac{p}{2}-1}(k+1)^{\frac{p}{2}-1}\sum_{i=0}^k\|\widetilde{e}_{i+1}\|^p\\
		\le&\ C\tau\sum_{i=0}^k\|X(t_{i+1})-\widetilde{X}^N_{i+1}\|^{p}(1+\|X(t_{i+1})\|_{L^6(\mathcal{D})}^{2p}+\|\widetilde{X}^N_{i+1}\|_{L^6(\mathcal{D})}^{2p}) + C\tau \sum_{i=0}^k\|\widetilde{e}_{i+1}\|^p.
	\end{align*}
	By the H\"older inequality, Theorem \ref{t10.3.1}, \eqref{eq10.5.4} and \eqref{eq10.5.5}, we have
	\begin{align*}
		\mathbb{E}\|\widetilde{e}_{k+1}\|^{p} 
		\le&\ C\tau\sum_{i=0}^k\big(\mathbb{E}\|X(t_{i+1})-\widetilde{X}^N_{i+1}\|^{2p}\big)^{\frac{1}{2}}\big(\mathbb{E}(1+\|X(t_{i+1})\|_{L^6(\mathcal{D})}^{2p}+\|\widetilde{X}^N_{i+1}\|_{L^6(\mathcal{D})}^{2p})^2\big)^{\frac{1}{2}}\\ 
		&\ + C\tau \sum_{i=0}^k\mathbb{E}\|\widetilde{e}_{i+1}\|^p\\
		\le&\ C(\tau^{\frac{2H+\gamma-1}{2}}+\lambda_N^{-\frac{2H+\gamma-1}{2}})^p + C\tau\sum_{i=0}^{k}\mathbb{E}\|\widetilde{e}_{i+1}\|^p.
	\end{align*}
	From a discrete Gronwall's inequality, it follows that
	\begin{equation*}
		\|\widetilde{e}_{k+1}\|_{L^p(\Omega;\mathcal{H})} \le C(\tau^{\frac{2H+\gamma-1}{2}}+\lambda_N^{-\frac{2H+\gamma-1}{2}}).
	\end{equation*}
	
	Therefore, we finally obtain
	\begin{align*}
		\|X(T)-X^N_K\|_{L^p(\Omega;\mathcal{H})} \le&\ \|X(T)-\widetilde{X}^N_K\|_{L^p(\Omega;\mathcal{H})} + \|\widetilde{X}^N_K-X^N_K\|_{L^p(\Omega;\mathcal{H})}\\ 
		\le&\ C(\tau^{\frac{2H+\gamma-1}{2}}+\lambda_N^{-\frac{2H+\gamma-1}{2}}).
	\end{align*}
	Thus the proof is completed.
\end{proof}

\begin{remark}
	Notice that the spatial and temporal strong convergence orders coincide with the corresponding regularity of the exact mild solution, hence the error estimates above exhibit optimal convergence order.
\end{remark}

\section{Numerical experiments}
\label{Sect10.6}

Consider a stochastic Allen-Cahn equation for $(t,x)\in (0,1)\times(0,1)$
\begin{equation*}
	\begin{aligned}
		dX(t,x)-\Delta X(t,x)dt =&\ (X(t,x)-X^3(t,x))dt+dW^H(t),\\
		X(0,x) =&\ \sin(\pi x),
	\end{aligned}
\end{equation*}
where the covariance operator $Q$ of $W^H(t)$ has eigenvalues $q_j=j^{-1.001}$.  Then, (A1) is fulfilled with $\gamma=1$.

\begin{figure}[H]
	\centering
	\includegraphics[width=0.48\textwidth]{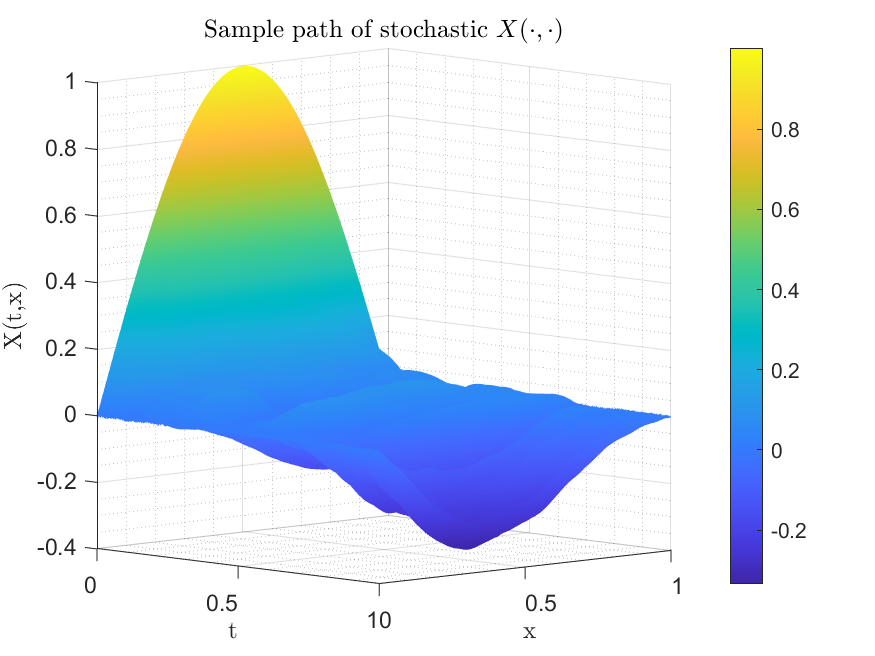}
	\includegraphics[width=0.48\textwidth]{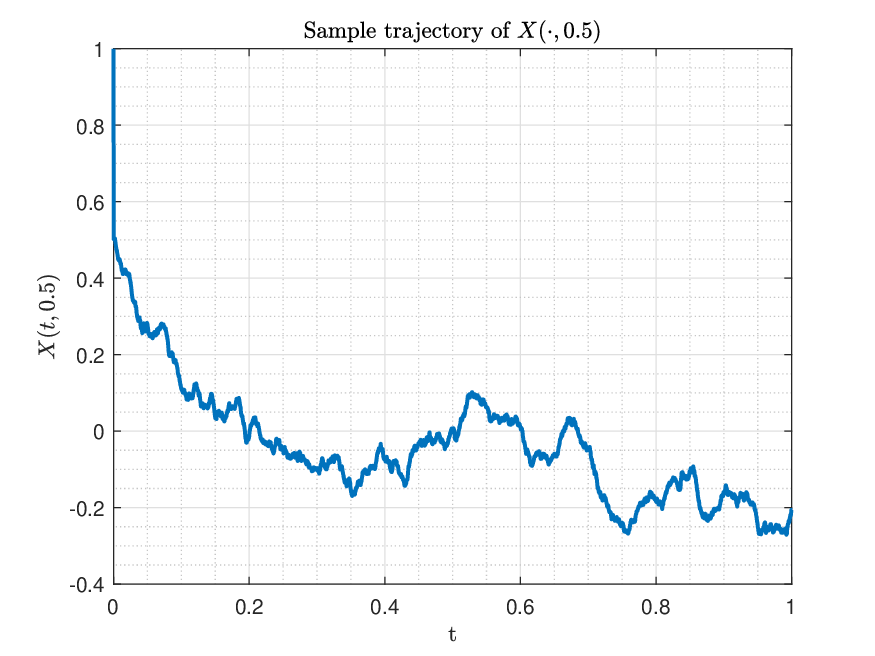}
	\caption{Sample path and contour slice ($H = 0.75$)}
	\label{figure10.1}
\end{figure}

\begin{figure}[H]
	\centering
	\includegraphics[width=0.48\textwidth]{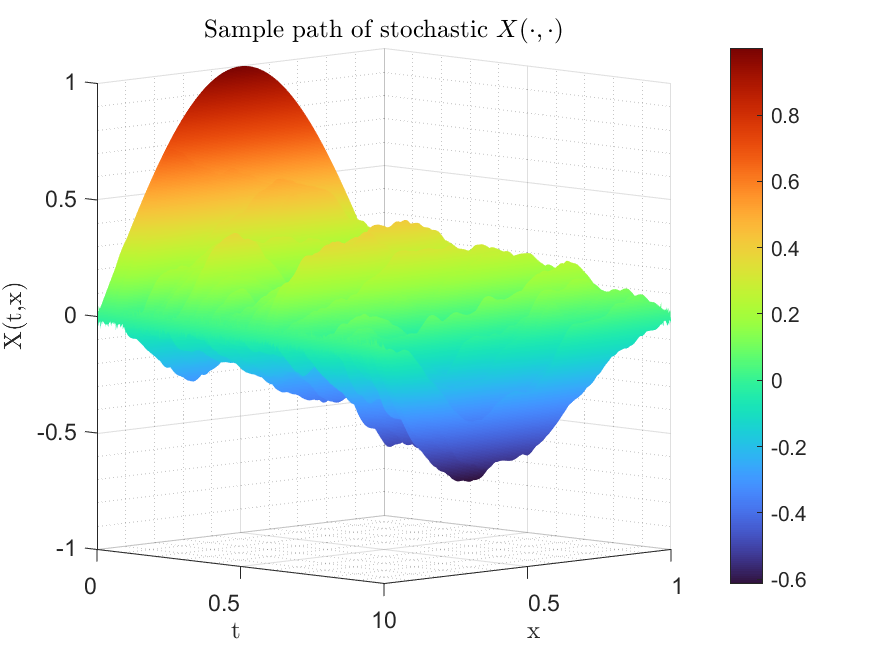}
	\includegraphics[width=0.48\textwidth]{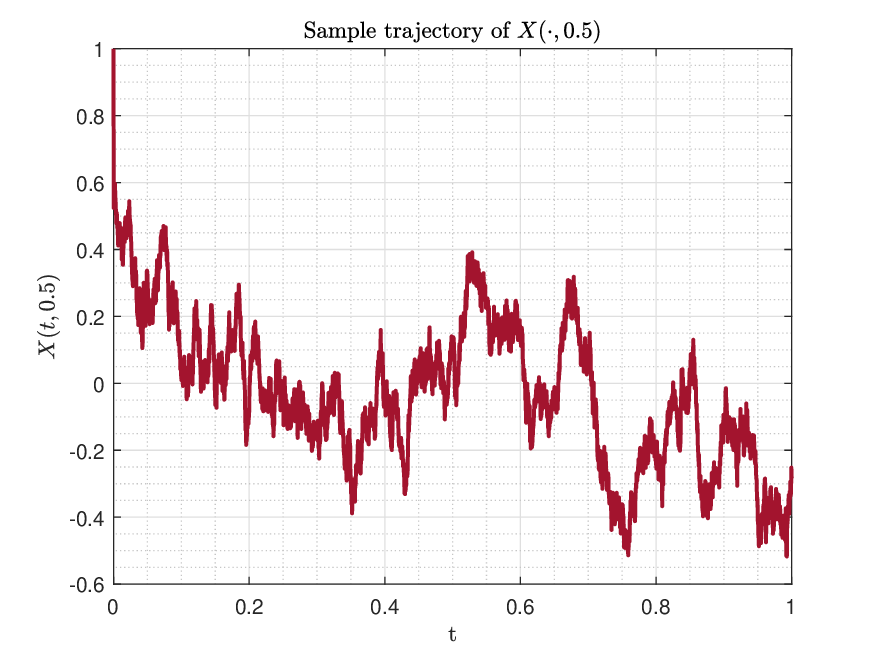}
	\caption{Sample path and contour slice ($H = 0.55$)}
	\label{figure10.3}
\end{figure}

We choose  $\tau = \frac{1}{1000}$ and $N=64$ to simulate a sample path and its contour slice at fixed space point $x=0.5\in\mathcal{D}$  of the solution for $H=0.75$, and $H=0.55$, respectively,  see Figures \ref{figure10.1} and \ref{figure10.3}. We observe that a smaller Hurst parameter  corresponds to stronger noise perturbation, indicating that the fBm becomes rougher.

\begin{figure}[H]
	\centering
	\includegraphics[width=0.48\textwidth]{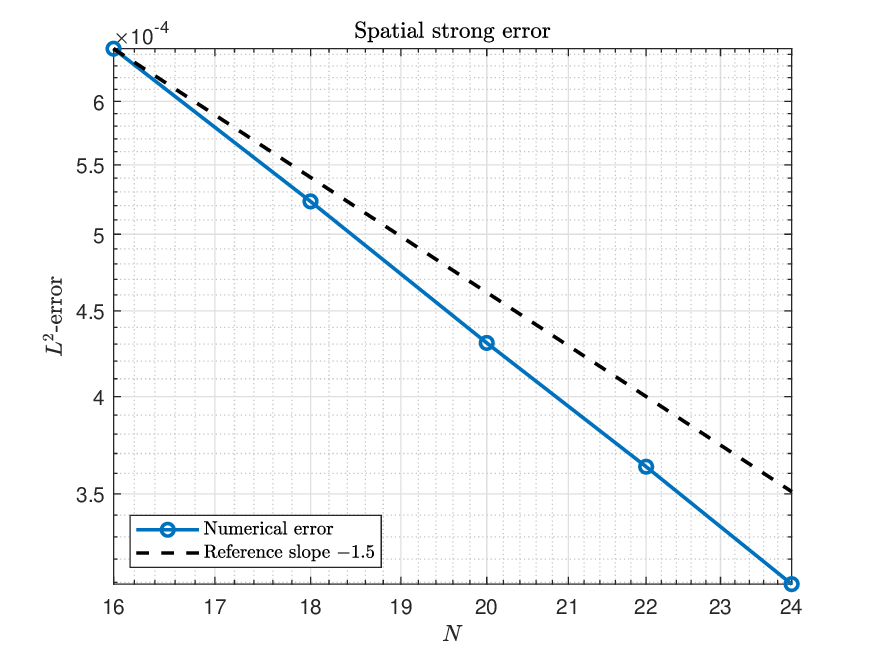}
	\includegraphics[width=0.48\textwidth]{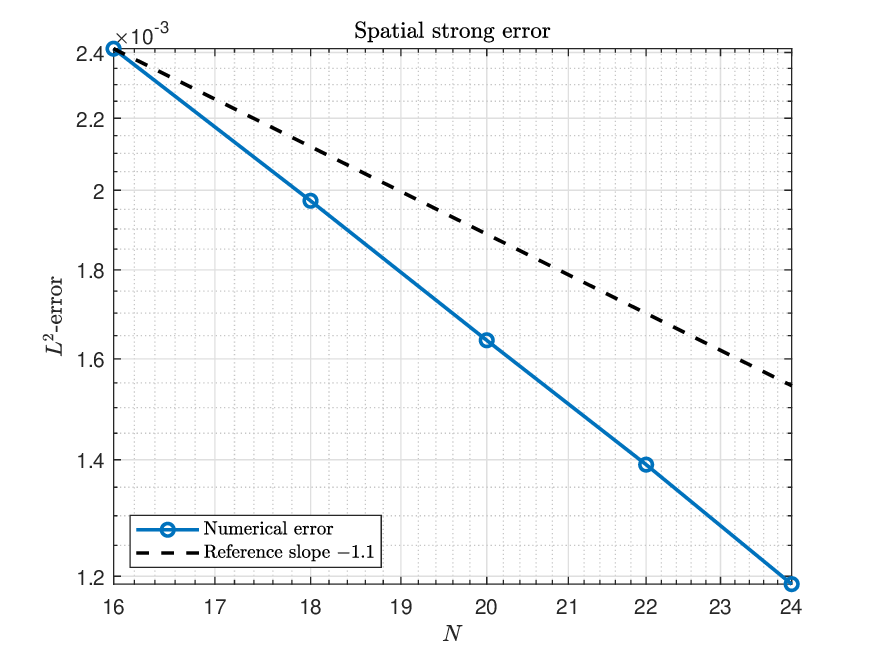}
	\caption{Spatial convergence orders. Left: $H = 0.75$, Right: $H = 0.55$.}
	\label{figure10.2}
\end{figure}

In order to test the spatial convergence rate, we fix time step size $\tau = \frac{1}{1000}$ and compute $M=1000$ independent sample trajectories for each $N_i = 16,18,20,22,24$ and $H=0.75,0.55$, respectively, and regard the numerical solution computed with $N_{\text{ref}} = 64$ as the reference 'real' solution. The corresponding numerical convergence orders are shown in Figure \ref{figure10.2}.

\begin{figure}[H]
	\centering
	\includegraphics[width=0.48\textwidth]{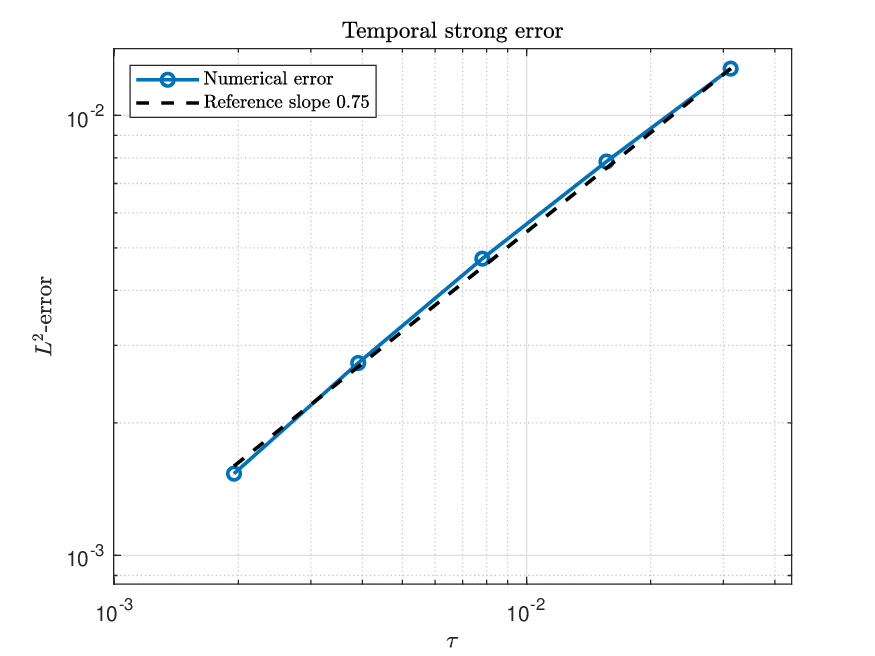}
	\includegraphics[width=0.48\textwidth]{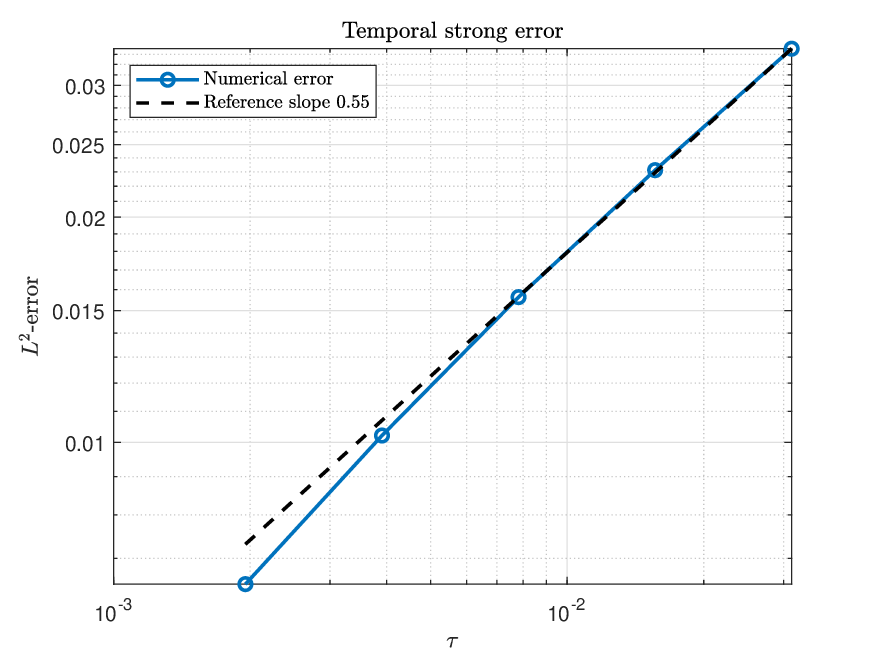}
	\caption{Temporal convergence orders. Left: $H = 0.75$, Right: $H = 0.55$.}
	\label{figure10.4}
\end{figure}

We fix $N=64$ and take $\tau_j = 2^{-j}$ $(j=5,6,7,8,9)$ to compute $M=1000$ independent sample trajectories for  $H=0.75$ and $0.55$, respectively, and regard the numerical solution computed with $\tau_{\text{ref}} = 2^{-12}$ as the reference 'real' solution. The corresponding temporal numerical convergence orders are shown in Figure \ref{figure10.4}.

\section*{Acknowledgement}

The work is supported by National Natural Science Foundation of China (12571428) and the Project for Enhancing the Research and Innovation Capacity of Doctoral Candidates at Jilin University (2025KC028). The authors would like to thank the Editor and the anonymous reviewers for their careful reading and valuable comments, which have greatly improved the quality of this manuscript.

\bibliographystyle{plain}
\bibliography{references}

@article {Larsson2015,
	AUTHOR = {Kov\'{a}cs, Mih\'{a}ly and Larsson, Stig and Lindgren, Fredrik},
	TITLE = {On the backward {E}uler approximation of the stochastic
	{A}llen-{C}ahn equation},
	JOURNAL = {J. Appl. Probab.},
	FJOURNAL = {Journal of Applied Probability},
	VOLUME = {52},
	YEAR = {2015},
	NUMBER = {2},
	PAGES = {323--338},
	ISSN = {0021-9002,1475-6072},
	MRCLASS = {65M75 (35R60 60H15 60H35)},
	MRNUMBER = {3372078},
	DOI = {10.1239/jap/1437658601},
	URL = {https://doi.org/10.1239/jap/1437658601},
}

@article {Kovacs2018,
	AUTHOR = {Kov\'{a}cs, Mih\'{a}ly and Larsson, Stig and Lindgren, Fredrik},
	TITLE = {On the discretisation in time of the stochastic {A}llen-{C}ahn
	equation},
	JOURNAL = {Math. Nachr.},
	FJOURNAL = {Mathematische Nachrichten},
	VOLUME = {291},
	YEAR = {2018},
	NUMBER = {5-6},
	PAGES = {966--995},
	ISSN = {0025-584X,1522-2616},
	MRCLASS = {60H15 (60H35 65M75)},
	MRNUMBER = {3795566},
	DOI = {10.1002/mana.201600283},
	URL = {https://doi.org/10.1002/mana.201600283},
}

@article {CuiJianbo2019,
	AUTHOR = {Cui, Jianbo and Hong, Jialin},
	TITLE = {Strong and weak convergence rates of a spatial approximation
	for stochastic partial differential equation with one-sided
	{L}ipschitz coefficient},
	JOURNAL = {SIAM J. Numer. Anal.},
	FJOURNAL = {SIAM Journal on Numerical Analysis},
	VOLUME = {57},
	YEAR = {2019},
	NUMBER = {4},
	PAGES = {1815--1841},
	ISSN = {0036-1429,1095-7170},
	MRCLASS = {60H35 (60H15 65M12 65M60 65M75)},
	MRNUMBER = {3984308},
	MRREVIEWER = {Minoo\ Kamrani},
	DOI = {10.1137/18M1215554},
	URL = {https://doi.org/10.1137/18M1215554},
}

@article {CuiJianbo2021,
	AUTHOR = {Cui, Jianbo and Hong, Jialin and Sun, Liying},
	TITLE = {Weak convergence and invariant measure of a full
	discretization for parabolic {SPDE}s with non-globally
	{L}ipschitz coefficients},
	JOURNAL = {Stochastic Process. Appl.},
	FJOURNAL = {Stochastic Processes and their Applications},
	VOLUME = {134},
	YEAR = {2021},
	PAGES = {55--93},
	ISSN = {0304-4149,1879-209X},
	MRCLASS = {60H15 (37L40 60H35)},
	MRNUMBER = {4200853},
	MRREVIEWER = {David\ Cohen},
	DOI = {10.1016/j.spa.2020.12.003},
	URL = {https://doi.org/10.1016/j.spa.2020.12.003},
}

@article {Cerrai2003,
	AUTHOR = {Cerrai, Sandra},
	TITLE = {Stochastic reaction-diffusion systems with multiplicative
	noise and non-{L}ipschitz reaction term},
	JOURNAL = {Probab. Theory Related Fields},
	FJOURNAL = {Probability Theory and Related Fields},
	VOLUME = {125},
	YEAR = {2003},
	NUMBER = {2},
	PAGES = {271--304},
	ISSN = {0178-8051,1432-2064},
	MRCLASS = {60H15 (35K57 35R60 47N30)},
	MRNUMBER = {1961346},
	MRREVIEWER = {B.\ G.\ Pachpatte},
	DOI = {10.1007/s00440-002-0230-6},
	URL = {https://doi.org/10.1007/s00440-002-0230-6},
}

@article {QiRuisheng2019,
	AUTHOR = {Qi, Ruisheng and Wang, Xiaojie},
	TITLE = {Optimal error estimates of {G}alerkin finite element methods
	for stochastic {A}llen-{C}ahn equation with additive noise},
	JOURNAL = {J. Sci. Comput.},
	FJOURNAL = {Journal of Scientific Computing},
	VOLUME = {80},
	YEAR = {2019},
	NUMBER = {2},
	PAGES = {1171--1194},
	ISSN = {0885-7474,1573-7691},
	MRCLASS = {60H35 (60H15 65M60 65M75)},
	MRNUMBER = {3977202},
	DOI = {10.1007/s10915-019-00973-8},
	URL = {https://doi.org/10.1007/s10915-019-00973-8},
}

@article {WangXiaojie2020,
	AUTHOR = {Wang, Xiaojie},
	TITLE = {An efficient explicit full-discrete scheme for strong
	approximation of stochastic {A}llen-{C}ahn equation},
	JOURNAL = {Stochastic Process. Appl.},
	FJOURNAL = {Stochastic Processes and their Applications},
	VOLUME = {130},
	YEAR = {2020},
	NUMBER = {10},
	PAGES = {6271--6299},
	ISSN = {0304-4149,1879-209X},
	MRCLASS = {65M70 (60H15 60H35 65M15 65M75)},
	MRNUMBER = {4140034},
	MRREVIEWER = {Ali\ M. S. Sayfy},
	DOI = {10.1016/j.spa.2020.05.011},
	URL = {https://doi.org/10.1016/j.spa.2020.05.011},
}

@article {Shenjie2023,
	AUTHOR = {Huang, Can and Shen, Jie},
	TITLE = {Stability and convergence analysis of a fully discrete
	semi-implicit scheme for stochastic {A}llen-{C}ahn equations
	with multiplicative noise},
	JOURNAL = {Math. Comp.},
	FJOURNAL = {Mathematics of Computation},
	VOLUME = {92},
	YEAR = {2023},
	NUMBER = {344},
	PAGES = {2685--2713},
	ISSN = {0025-5718,1088-6842},
	MRCLASS = {65N12 (65E05 65N35)},
	MRNUMBER = {4628763},
	DOI = {10.1090/mcom/3846},
	URL = {https://doi.org/10.1090/mcom/3846},
}

@article {Debussche2011,
	AUTHOR = {Debussche, Arnaud},
	TITLE = {Weak approximation of stochastic partial differential
	equations: the nonlinear case},
	JOURNAL = {Math. Comp.},
	FJOURNAL = {Mathematics of Computation},
	VOLUME = {80},
	YEAR = {2011},
	NUMBER = {273},
	PAGES = {89--117},
	ISSN = {0025-5718,1088-6842},
	MRCLASS = {65C30 (60H15 60H35 65M15)},
	MRNUMBER = {2728973},
	MRREVIEWER = {Peter\ E.\ Kloeden},
	DOI = {10.1090/S0025-5718-2010-02395-6},
	URL = {https://doi.org/10.1090/S0025-5718-2010-02395-6},
}

@book {Kruse2014,
	AUTHOR = {Kruse, Raphael},
	TITLE = {Strong and weak approximation of semilinear stochastic
	evolution equations},
	SERIES = {Lecture Notes in Mathematics},
	VOLUME = {2093},
	PUBLISHER = {Springer, Cham},
	YEAR = {2014},
	PAGES = {xiv+177},
	ISBN = {978-3-319-02230-7; 978-3-319-02231-4},
	MRCLASS = {60H15 (35R60 60H07 65-02 65Cxx)},
	MRNUMBER = {3154916},
	MRREVIEWER = {Roger\ Pettersson},
	DOI = {10.1007/978-3-319-02231-4},
	URL = {https://doi.org/10.1007/978-3-319-02231-4},
}

@article {Brehier2019,
	AUTHOR = {Br\'{e}hier, Charles-Edouard and Gouden\`ege, Ludovic},
	TITLE = {Analysis of some splitting schemes for the stochastic
	{A}llen-{C}ahn equation},
	JOURNAL = {Discrete Contin. Dyn. Syst. Ser. B},
	FJOURNAL = {Discrete and Continuous Dynamical Systems. Series B. A Journal
	Bridging Mathematics and Sciences},
	VOLUME = {24},
	YEAR = {2019},
	NUMBER = {8},
	PAGES = {4169--4190},
	ISSN = {1531-3492,1553-524X},
	MRCLASS = {65M75 (35K91 35R60 60H15 60H35 82C26)},
	MRNUMBER = {3986273},
	DOI = {10.3934/dcdsb.2019077},
	URL = {https://doi.org/10.3934/dcdsb.2019077},
}

@article {Brehier2019_2,
	AUTHOR = {Br\'{e}hier, Charles-Edouard and Cui, Jianbo and Hong, Jialin},
	TITLE = {Strong convergence rates of semidiscrete splitting
	approximations for the stochastic {A}llen-{C}ahn equation},
	JOURNAL = {IMA J. Numer. Anal.},
	FJOURNAL = {IMA Journal of Numerical Analysis},
	VOLUME = {39},
	YEAR = {2019},
	NUMBER = {4},
	PAGES = {2096--2134},
	ISSN = {0272-4979,1464-3642},
	MRCLASS = {65L60 (65C50)},
	MRNUMBER = {4019051},
	DOI = {10.1093/imanum/dry052},
	URL = {https://doi.org/10.1093/imanum/dry052},
}

@book {Nualart2006,
	AUTHOR = {Nualart, David},
	TITLE = {The {M}alliavin calculus and related topics},
	SERIES = {Probability and its Applications (New York)},
	EDITION = {Second},
	PUBLISHER = {Springer-Verlag, Berlin},
	YEAR = {2006},
	PAGES = {xiv+382},
	ISBN = {978-3-540-28328-7; 3-540-28328-5},
	MRCLASS = {60-02 (60H07 60H30)},
	MRNUMBER = {2200233},
	MRREVIEWER = {Daniel\ Ocone},
}

@book {Thomee2006,
	AUTHOR = {Thom\'{e}e, Vidar},
	TITLE = {Galerkin finite element methods for parabolic problems},
	SERIES = {Springer Series in Computational Mathematics},
	VOLUME = {25},
	EDITION = {Second},
	PUBLISHER = {Springer-Verlag, Berlin},
	YEAR = {2006},
	PAGES = {xii+370},
	ISBN = {978-3-540-33121-6; 3-540-33121-2},
	MRCLASS = {65-02 (65M15 65M60)},
	MRNUMBER = {2249024},
}

@book {DaPrato2014,
	AUTHOR = {Da Prato, Giuseppe and Zabczyk, Jerzy},
	TITLE = {Stochastic equations in infinite dimensions},
	SERIES = {Encyclopedia of Mathematics and its Applications},
	VOLUME = {152},
	EDITION = {Second},
	PUBLISHER = {Cambridge University Press, Cambridge},
	YEAR = {2014},
	PAGES = {xviii+493},
	ISBN = {978-1-107-05584-1},
	MRCLASS = {60H15 (34F05 34Gxx)},
	MRNUMBER = {3236753},
	MRREVIEWER = {David\ Nualart},
	DOI = {10.1017/CBO9781107295513},
	URL = {https://doi.org/10.1017/CBO9781107295513},
}

@article {WangXiaojie2021,
	AUTHOR = {Cai, Meng and Gan, Siqing and Wang, Xiaojie},
	TITLE = {Weak convergence rates for an explicit full-discretization of
	stochastic {A}llen-{C}ahn equation with additive noise},
	JOURNAL = {J. Sci. Comput.},
	FJOURNAL = {Journal of Scientific Computing},
	VOLUME = {86},
	YEAR = {2021},
	NUMBER = {3},
	PAGES = {Paper No. 34, 30},
	ISSN = {0885-7474,1573-7691},
	MRCLASS = {65M70 (35Q74 60H15 60H35 65M12)},
	MRNUMBER = {4200962},
	MRREVIEWER = {Sanda\ Micula},
	DOI = {10.1007/s10915-020-01378-8},
	URL = {https://doi.org/10.1007/s10915-020-01378-8},
}

@article {CaiMeng2024,
	AUTHOR = {Cai, Meng and Gan, Siqing and Wang, Xiaojie},
	TITLE = {Weak approximations of stochastic partial differential
	equations with fractional noise},
	JOURNAL = {J. Comput. Math.},
	FJOURNAL = {Journal of Computational Mathematics},
	VOLUME = {42},
	YEAR = {2024},
	NUMBER = {3},
	PAGES = {735--754},
	ISSN = {0254-9409,1991-7139},
	MRCLASS = {65C30 (60H15 60H35)},
	MRNUMBER = {4729057},
	DOI = {10.4208/jcm.2203-m2021-0194},
	URL = {https://doi.org/10.4208/jcm.2203-m2021-0194},
}

@book {ZhangZhongqiang2017,
	AUTHOR = {Zhang, Zhongqiang and Karniadakis, George Em},
	TITLE = {Numerical methods for stochastic partial differential
	equations with white noise},
	SERIES = {Applied Mathematical Sciences},
	VOLUME = {196},
	PUBLISHER = {Springer, Cham},
	YEAR = {2017},
	PAGES = {xv+394},
	ISBN = {978-3-319-57510-0; 978-3-319-57511-7},
	MRCLASS = {60-02 (60H10 60H15 60H35 65-02 65M75 65N75)},
	MRNUMBER = {3700670},
	MRREVIEWER = {Jos\'e\ Eduardo\ Souza de Cursi},
	DOI = {10.1007/978-3-319-57511-7},
	URL = {https://doi.org/10.1007/978-3-319-57511-7},
}

@article {CaiMeng2023,
	AUTHOR = {Cai, Meng and Gan, Siqing and Hu, Yaozhong},
	TITLE = {Weak convergence of the backward {E}uler method for stochastic
	{C}ahn-{H}illiard equation with additive noise},
	JOURNAL = {Appl. Numer. Math.},
	FJOURNAL = {Applied Numerical Mathematics. An IMACS Journal},
	VOLUME = {188},
	YEAR = {2023},
	PAGES = {1--20},
	ISSN = {0168-9274,1873-5460},
	MRCLASS = {65C30 (65M60)},
	MRNUMBER = {4563539},
	MRREVIEWER = {Yunzhang\ Li},
	DOI = {10.1016/j.apnum.2023.02.015},
	URL = {https://doi.org/10.1016/j.apnum.2023.02.015},
}

@book {Stuart1996,
	AUTHOR = {Stuart, A. M. and Humphries, A. R.},
	TITLE = {Dynamical systems and numerical analysis},
	SERIES = {Cambridge Monographs on Applied and Computational Mathematics},
	VOLUME = {2},
	PUBLISHER = {Cambridge University Press, Cambridge},
	YEAR = {1996},
	PAGES = {xxii+685},
	ISBN = {0-521-49672-1},
	MRCLASS = {65-02 (58Fxx 65L05 65L07)},
	MRNUMBER = {1402909},
	MRREVIEWER = {Mark\ J.\ Friedman},
}

@article {Brezis2001,
	AUTHOR = {Brezis, Haim and Mironescu, Petru},
	TITLE = {Composition in fractional {S}obolev spaces},
	JOURNAL = {Discrete Contin. Dynam. Systems},
	FJOURNAL = {Discrete and Continuous Dynamical Systems},
	VOLUME = {7},
	YEAR = {2001},
	NUMBER = {2},
	PAGES = {241--246},
	ISSN = {1078-0947,1553-5231},
	MRCLASS = {46E35 (47B33)},
	MRNUMBER = {1808397},
	MRREVIEWER = {Miguel\ A.\ Sanz Alix},
	DOI = {10.3934/dcds.2001.7.241},
	URL = {https://doi.org/10.3934/dcds.2001.7.241},
}

@book {Nourdin2012,
	AUTHOR = {Nourdin, Ivan},
	TITLE = {Selected aspects of fractional {B}rownian motion},
	SERIES = {Bocconi \& Springer Series},
	VOLUME = {4},
	PUBLISHER = {Springer, Milan; Bocconi University Press, Milan},
	YEAR = {2012},
	PAGES = {x+122},
	ISBN = {978-88-470-2822-7; 978-88-470-2823-4},
	MRCLASS = {60G15 (46L54 60F05 60G22 60H07)},
	MRNUMBER = {3076266},
	MRREVIEWER = {Laurent\ Decreusefond},
	DOI = {10.1007/978-88-470-2823-4},
	URL = {https://doi.org/10.1007/978-88-470-2823-4},
}

@article {WangXiaojie2017,
	AUTHOR = {Wang, Xiaojie and Qi, Ruisheng and Jiang, Fengze},
	TITLE = {Sharp mean-square regularity results for {SPDE}s with
	fractional noise and optimal convergence rates for the
	numerical approximations},
	JOURNAL = {BIT},
	FJOURNAL = {BIT. Numerical Mathematics},
	VOLUME = {57},
	YEAR = {2017},
	NUMBER = {2},
	PAGES = {557--585},
	ISSN = {0006-3835,1572-9125},
	MRCLASS = {60H35 (35R11 35R60 60H15 65M75)},
	MRNUMBER = {3651090},
	DOI = {10.1007/s10543-016-0639-4},
	URL = {https://doi.org/10.1007/s10543-016-0639-4},
}

@book {DaPrato2004,
	AUTHOR = {Da Prato, Giuseppe},
	TITLE = {Kolmogorov equations for stochastic {PDE}s},
	SERIES = {Advanced Courses in Mathematics. CRM Barcelona},
	PUBLISHER = {Birkh\"auser Verlag, Basel},
	YEAR = {2004},
	PAGES = {x+182},
	ISBN = {3-7643-7216-8},
	MRCLASS = {60-02 (35K55 35R60 47D07 60H15)},
	MRNUMBER = {2111320},
	MRREVIEWER = {Ya.\ \=I.\ B\=\i lopol\cprime s\cprime ka},
	DOI = {10.1007/978-3-0348-7909-5},
	URL = {https://doi.org/10.1007/978-3-0348-7909-5},
}

@book {HuYaozhong2008,
	AUTHOR = {Biagini, Francesca and Hu, Yaozhong and \O ksendal, Bernt and
	Zhang, Tusheng},
	TITLE = {Stochastic calculus for fractional {B}rownian motion and
	applications},
	SERIES = {Probability and its Applications (New York)},
	PUBLISHER = {Springer-Verlag London, Ltd., London},
	YEAR = {2008},
	PAGES = {xii+329},
	ISBN = {978-1-85233-996-8},
	MRCLASS = {60G22 (60-02 60G15 60H05 60H07 60H30 93E20)},
	MRNUMBER = {2387368},
	MRREVIEWER = {Ivan\ Nourdin},
	DOI = {10.1007/978-1-84628-797-8},
	URL = {https://doi.org/10.1007/978-1-84628-797-8},
}

@article {WangYibo2025,
	AUTHOR = {Wang, Yibo and Cao, Wanrong},
	TITLE = {Strong convergence of a fully discrete scheme for stochastic
	{B}urgers equation with fractional-type noise},
	JOURNAL = {Adv. Comput. Math.},
	FJOURNAL = {Advances in Computational Mathematics},
	VOLUME = {51},
	YEAR = {2025},
	NUMBER = {2},
	PAGES = {Paper No. 15, 32},
	ISSN = {1019-7168,1572-9044},
	MRCLASS = {65C30 (65M12)},
	MRNUMBER = {4882894},
	DOI = {10.1007/s10444-025-10227-x},
	URL = {https://doi.org/10.1007/s10444-025-10227-x},
}

@article {Guasoni2006,
	AUTHOR = {Guasoni, Paolo},
	TITLE = {No arbitrage under transaction costs, with fractional
	{B}rownian motion and beyond},
	JOURNAL = {Math. Finance},
	FJOURNAL = {Mathematical Finance. An International Journal of Mathematics,
	Statistics and Financial Economics},
	VOLUME = {16},
	YEAR = {2006},
	NUMBER = {3},
	PAGES = {569--582},
	ISSN = {0960-1627,1467-9965},
	MRCLASS = {91B28 (60J25)},
	MRNUMBER = {2239592},
	MRREVIEWER = {Angelos\ Dassios},
	DOI = {10.1111/j.1467-9965.2006.00283.x},
	URL = {https://doi.org/10.1111/j.1467-9965.2006.00283.x},
}

@article {Mandelbrot1968,
	AUTHOR = {Mandelbrot, Benoit B. and Van Ness, John W.},
	TITLE = {Fractional {B}rownian motions, fractional noises and
	applications},
	JOURNAL = {SIAM Rev.},
	FJOURNAL = {SIAM Review. A Publication of the Society for Industrial and
	Applied Mathematics},
	VOLUME = {10},
	YEAR = {1968},
	PAGES = {422--437},
	ISSN = {1095-7200},
	MRCLASS = {60.40},
	MRNUMBER = {242239},
	MRREVIEWER = {D.\ R.\ Brillinger},
	DOI = {10.1137/1010093},
	URL = {https://doi.org/10.1137/1010093},
}

@INPROCEEDINGS{ChangShyang2011,
	author={Chang, Shyang},
	booktitle={2011 5th International Conference on Bioinformatics and Biomedical Engineering}, 
	title={Fractional Brownian Motion in Biomedical Signal Processing, Physiology, and Modern Physics}, 
	year={2011},
	volume={},
	number={},
	pages={1-4},
	doi={10.1109/icbbe.2011.5780232}}

@book {Shiryaev1999,
	AUTHOR = {Shiryaev, Albert N.},
	TITLE = {Essentials of stochastic finance},
	SERIES = {Advanced Series on Statistical Science \& Applied Probability},
	VOLUME = {3},
	NOTE = {Facts, models, theory,
	Translated from the Russian manuscript by N. Kruzhilin},
	PUBLISHER = {World Scientific Publishing Co., Inc., River Edge, NJ},
	YEAR = {1999},
	PAGES = {xvi+834},
	ISBN = {981-02-3605-0},
	MRCLASS = {91B28 (91-02)},
	MRNUMBER = {1695318},
	MRREVIEWER = {Jak\v sa\ Cvitani\'c},
	DOI = {10.1142/9789812385192},
	URL = {https://doi.org/10.1142/9789812385192},
}

@article{Simonsen2003,
	title={Measuring anti-correlations in the Nordic electricity spot market by wavelets},
	author={Simonsen, Ingve},
	journal={Physica A: Statistical Mechanics and its applications},
	volume={322},
	pages={597--606},
	year={2003},
	publisher={Elsevier}
}

@article {Duncan2009,
	AUTHOR = {Duncan, T. E. and Maslowski, B. and Pasik-Duncan, B.},
	TITLE = {Semilinear stochastic equations in a {H}ilbert space with a
	fractional {B}rownian motion},
	JOURNAL = {SIAM J. Math. Anal.},
	FJOURNAL = {SIAM Journal on Mathematical Analysis},
	VOLUME = {40},
	YEAR = {2009},
	NUMBER = {6},
	PAGES = {2286--2315},
	ISSN = {0036-1410,1095-7154},
	MRCLASS = {60H15 (60G18 60G22)},
	MRNUMBER = {2481295},
	MRREVIEWER = {Hong\ Xue},
	DOI = {10.1137/08071764X},
	URL = {https://doi.org/10.1137/08071764X},
}

@article {Grecksch1999,
	AUTHOR = {Grecksch, W. and Anh, V. V.},
	TITLE = {A parabolic stochastic differential equation with fractional
	{B}rownian motion input},
	JOURNAL = {Statist. Probab. Lett.},
	FJOURNAL = {Statistics \& Probability Letters},
	VOLUME = {41},
	YEAR = {1999},
	NUMBER = {4},
	PAGES = {337--346},
	ISSN = {0167-7152,1879-2103},
	MRCLASS = {60H15},
	MRNUMBER = {1666072},
	MRREVIEWER = {Nicholas\ Frangos},
	DOI = {10.1016/S0167-7152(98)00147-3},
	URL = {https://doi.org/10.1016/S0167-7152(98)00147-3},
}

@article {Maslowski2003,
	AUTHOR = {Maslowski, Bohdan and Nualart, David},
	TITLE = {Evolution equations driven by a fractional {B}rownian motion},
	JOURNAL = {J. Funct. Anal.},
	FJOURNAL = {Journal of Functional Analysis},
	VOLUME = {202},
	YEAR = {2003},
	NUMBER = {1},
	PAGES = {277--305},
	ISSN = {0022-1236,1096-0783},
	MRCLASS = {60H10 (34F05 35R60 37L55 60H15)},
	MRNUMBER = {1994773},
	MRREVIEWER = {M.\ Z\"ahle},
	DOI = {10.1016/S0022-1236(02)00065-4},
	URL = {https://doi.org/10.1016/S0022-1236(02)00065-4},
}

@article {CaoYanzhao2017,
	AUTHOR = {Cao, Yanzhao and Hong, Jialin and Liu, Zhihui},
	TITLE = {Approximating stochastic evolution equations with additive
	white and rough noises},
	JOURNAL = {SIAM J. Numer. Anal.},
	FJOURNAL = {SIAM Journal on Numerical Analysis},
	VOLUME = {55},
	YEAR = {2017},
	NUMBER = {4},
	PAGES = {1958--1981},
	ISSN = {0036-1429,1095-7170},
	MRCLASS = {60H35 (60H15 65M60 65M75)},
	MRNUMBER = {3686802},
	MRREVIEWER = {Minoo\ Kamrani},
	DOI = {10.1137/16M1056122},
	URL = {https://doi.org/10.1137/16M1056122},
}

@article {CaoYanzhao2018,
	AUTHOR = {Cao, Yanzhao and Hong, Jialin and Liu, Zhihui},
	TITLE = {Finite element approximations for second-order stochastic
	differential equation driven by fractional {B}rownian motion},
	JOURNAL = {IMA J. Numer. Anal.},
	FJOURNAL = {IMA Journal of Numerical Analysis},
	VOLUME = {38},
	YEAR = {2018},
	NUMBER = {1},
	PAGES = {184--197},
	ISSN = {0272-4979,1464-3642},
	MRCLASS = {65M75 (60G22 60H10 60H15 65M60)},
	MRNUMBER = {3800019},
	MRREVIEWER = {Peter\ E.\ Kloeden},
	DOI = {10.1093/imanum/drx004},
	URL = {https://doi.org/10.1093/imanum/drx004},
}

@article{VanNeerven2008,
	title={Stochastic evolution equations},
	author={Van Neerven, JMAM},
	journal={ISEM lecture notes},
	year={2008}
}

@article {ZhangZou2026JSC,
	AUTHOR = {Zhang, Minxing and Zou, Yongkui and Zhang, Ran and Cao,
	Yanzhao},
	TITLE = {Weak {C}onvergence of {D}rift-{I}mplicit {E}uler and
	{S}pectral {G}alerkin {A}pproximation to {S}tochastic
	{A}llen--{C}ahn {E}quation {D}riven by {M}ultiplicative
	{T}race-{C}lass {N}oise},
	JOURNAL = {J. Sci. Comput.},
	FJOURNAL = {Journal of Scientific Computing},
	VOLUME = {107},
	YEAR = {2026},
	NUMBER = {1},
	PAGES = {Paper No. 33},
	ISSN = {0885-7474,1573-7691},
	MRCLASS = {60H15 (60H35 65C30)},
	MRNUMBER = {5047196},
	DOI = {10.1007/s10915-026-03240-9},
	URL = {https://doi.org/10.1007/s10915-026-03240-9},
}

\end{document}